\documentclass[11pt,a4paper,reqno]{amsart}

\usepackage[a4paper,hmargin=3cm,vmargin=2.5cm]{geometry}

\usepackage[T1]{fontenc}
\usepackage{times}
\usepackage{amsmath,amssymb,amsthm,mathtools}
\usepackage[shortlabels]{enumitem}
\usepackage[foot]{amsaddr}
\usepackage{cite}
\usepackage{graphicx,xcolor,tikz,pgfplots}
\usepackage[hidelinks]{hyperref}
\usepackage[capitalise,noabbrev]{cleveref}

\pgfplotsset{compat=1.16}
\pgfplotsset{shortlegend/.style={legend image code/.code={\draw[mark repeat=2,mark phase=2,##1] plot coordinates {(0cm,0cm) (0.2cm,0cm) (0.4cm,0cm)};}}}
\graphicspath{{../}}
\newtheorem{theorem}{Theorem}[section]
\newtheorem{corollary}[theorem]{Corollary}
\newtheorem{lemma}[theorem]{Lemma}
\newtheorem{proposition}[theorem]{Proposition}

\newtheorem{remark}[theorem]{Remark}

\newtheorem{assumption}[theorem]{Assumption}

\crefname{assumption}{Assumption}{Assumptions}
\crefname{example}{Example}{Examples}
\crefname{section}{Section}{Sections}
\crefname{subsection}{Section}{Sections}
\crefname{subsubsection}{Section}{Sections}
\crefname{appendix}{Appendix}{Appendices}

\AddToHook{env/corollary/begin}{\crefalias{theorem}{corollary}}
\AddToHook{env/lemma/begin}{\crefalias{theorem}{lemma}}
\AddToHook{env/proposition/begin}{\crefalias{theorem}{proposition}}
\AddToHook{env/definition/begin}{\crefalias{theorem}{definition}}
\AddToHook{env/remark/begin}{\crefalias{theorem}{remark}}
\AddToHook{env/example/begin}{\crefalias{theorem}{example}}
\AddToHook{env/conj/begin}{\crefalias{theorem}{conj}}
\AddToHook{env/assumption/begin}{\crefalias{theorem}{assumption}}

\newcommand{\R}{\mathbb{R}}
\newcommand{\N}{\mathbb{N}}
\newcommand{\calN}{\mathcal{N}}
\newcommand{\calX}{\mathcal{X}}
\newcommand{\calZ}{\mathcal{Z}}
\newcommand{\bbK}{\mathbf{K}}

\newcommand{\dt}{\Delta t}

\newcommand{\norm}[1]{\left\|#1\right\|}
\newcommand{\delays}{\tau}

\title[Kernel interpolation in delay coordinates]{Error Bounds for Kernel Interpolation in Delay Coordinates}

\author[M. Schaller]{Manuel Schaller$^1$}
\address{$^1$Technische Universit\"at Chemnitz, Reichenhainer Stra\ss e 41, 09126 Chemnitz, Germany\newline
  Mail: \textsc{\href{mailto:manuel.schaller@math.tu-chemnitz.de}{manuel.schaller@math.tu-chemnitz.de}}}
\author[S. Taylor]{Seth Taylor$^2$}
\address{$^2$Department of Computer Science, University of Saskatchewan, Saskatoon, SK, Canada\newline
  Mail: \textsc{\href{mailto:seth.taylor@usask.ca}{seth.taylor@usask.ca}}}

\thanks{The discussions which led to this work started at the workshop \emph{Kernel Approximation and Gaussian Processes: Integrating and Expanding Perspectives} (26w5635) at the Banff International Research Station (BIRS), September 13--18, 2026. We thank the organizers and the BIRS staff for their hospitality. S.T. gratefully acknowledges that this research was supported in part by the PIMS CRG on Structure-Preserving Discretizations and their Applications, NSERC through its Alliance Advantage program, and ECCC through its Grants \& Contributions program.}
\subjclass[2020]{65D12, 
65D05, 
41A25, 
46E22, 
46E35, 
37M10
}
\hypersetup{
  pdftitle={Error Bounds for Kernel Interpolation in Delay Coordinates},
  pdfauthor={M. Schaller and S. Taylor}
}

\begin{document}

\begin{abstract}
Delay-coordinate methods enable the prediction of a measurement of a dynamical system from a sequence of past measurements without requiring access to its internal state. Their theoretical foundation lies in embedding theorems that establish an equivalent representation of the dynamics in delay coordinates. In this work, we derive error bounds for kernel-based approximation of these dynamics constructed solely from measurement data. Our analysis leverages the fact that the delay vectors lie on a lower-dimensional submanifold in the embedding space and that kernel interpolation of the delay-embedded system is equivalent to kernel interpolation on the state domain using a pullback kernel.
We show that the native space of the pullback kernel is a Sobolev space on the state domain, whose order is the Sobolev order of the kernel reduced by half the codimension of this submanifold. Combined with existing sampling inequalities, this yields uniform bounds for the one-step error in terms of the fill distance of the states and of the delay vectors. By formulating the approximation problem on the embedded state domain, we obtain bounds in which the fill distance scales with the intrinsic dimension of the state space, independently of the number of delays. We further derive multi-step error bounds as well as bounds for the reconstruction of the state. We illustrate these findings with numerical experiments for the chaotic H\'enon map, the Duffing oscillator, and the Lorenz 63 system.
\end{abstract}

\maketitle
\noindent\textbf{Keywords:} kernel interpolation, delay embedding, data-driven dynamics, error bounds
\par\smallskip

\section{Introduction}\label{sec:intro}

Data-driven models of dynamical systems are well established for prediction and control in situations in which first-principles models are not available \cite{ghadami2022data, bramburger2024data}. In many of these scenarios, the state of the system is not measured directly. Instead, one has access to a time series of an observed quantity such as the position of a mechanical system but not its velocity. An equivalent representation of the dynamics can, however, be reconstructed from windows of consecutive measurements under suitable conditions on the dynamics and the observation map.  By Takens' embedding theorem \cite{Take81, SaueYork91}, the delay map defines an embedding of the state space for a sufficiently large number $\delays$, e.g., $\delays = 2d+1$ for a $d$-dimensional state. Using this representation, the problem of generating predictions from partial observations can be formulated as a scattered data approximation problem in delay coordinates.\par

The formulation of time series prediction as an approximation problem in delay coordinates has a long history. Early approaches employed local approximations \cite{FarmSido87}, radial basis function predictors \cite{BrooLowe88,Casd89}, and global radial basis function models on delay vectors \cite{Smit92}. More recently, kernel methods on delay coordinates have been used for system identification \cite{PillDinu14} and data-adaptive kernel learning \cite{HamzOwha21}, and form the basis for nonlinear Laplacian spectral analysis \cite{GianMajd12} and kernel analog forecasting \cite{ZhaoGian16,AlexGian20,GilaGian21}. Despite their widespread use, comparatively less is known about the approximation error incurred when learning dynamics from finitely many measurements with a fixed number of delays. Much of the available theory concerns asymptotic regimes. For instance, consistency results for kernel analog forecasting and data-driven approximations of Koopman spectra have been established in the limit of large data with respect to an invariant measure \cite{AlexGian20,GilaGian21} or of infinitely many delays \cite{DasGian19}. Similar asymptotic analyses are available for Hankel dynamic mode decomposition in the limit of long time series \cite{ArbaMezi17} and the linear least squares filter in the limit of infinitely many delays \cite{KoltKund24}. For partially observed partial differential equations, the number of observables required for Koopman-based approximations is derived from an embedding theorem in \cite{PeitHard25}. A complementary perspective was developed in \cite{BerrDas23}, where a unified framework for delay-coordinate and reservoir computing methods relates the growth of prediction errors under iteration to the underlying dynamics (see also \cite{HartHook20,GrigHart23}).\par 

A central challenge in deriving quantitative approximation bounds in delay coordinates lies in the geometry of the approximation domain. For instance, in \cite{BoldSchi26}, error bounds for kernel interpolation of nonlinear autoregressive input-output models are employed for model predictive control under the assumption that the autoregressive map belongs to the native space of a kernel on a full-dimensional domain of delay coordinates. The delay vectors are, however, confined to the embedded image of the state domain in the delay space and the autoregressive map is naturally defined on this lower-dimensional submanifold. The theory of kernels restricted to submanifolds provides a natural framework to address this problem. Given a submanifold $S \subset \mathbb{R}^\delays$, the restriction of a kernel with native space $H^r(\R^{\delays})$ to the submanifold has a native space $H^{r-\delays'/2}(S)$ where $\delays'$ is the co-dimension of $S$. This characterization has been established for the sphere in \cite{NarcSun07} and for smooth compact embedded submanifolds without boundary in \cite[Theorem~5]{FuseWrig12}. The same loss of Sobolev regularity holds for traces on smooth compact embedded submanifolds with boundary, cf.\ \cite[Lemma~5.1]{HangRiegWrig26}. These results are used in \cite{FiscWend26} for the approximation of maps between manifolds, and kernels defined intrinsically on closed manifolds are analyzed, e.g., in \cite{HangNarc10,HangNarc12}. Combined with sampling inequalities \cite{NarcWard05,Wend04}, such native space characterizations yield error bounds that account for the intrinsic geometry of the data. \par

\medskip

\textbf{Contributions}.  
In this work, we establish uniform prediction error bounds for kernel models constructed from finitely many delayed scalar observations of an autonomous dynamical system. The bounds provide explicit convergence rates in the fill distance of the observed delay vectors and leverage the geometry of the embedded state domain by using a pullback kernel under the delay map. This allows us to characterize the regularity of the autoregressive map directly in terms of the regularity of the underlying dynamics and the observation map. In particular, the scaling of the fill distance with the number of samples is governed by the intrinsic dimension of the state space, independently of the number of delays. To the best of our knowledge, uniform error bounds with rates in the fill distance have not previously been established for kernel interpolation with finitely many delays in this partially observed setting.\par

\medskip

\textbf{Outline}. In \cref{sec:setting} we begin by describing the data-driven approximation problem and its formulation as pullback kernel interpolation under the delay map. In \cref{sec:native}, we then demonstrate that the native space characterization of restricted kernels holds for submanifolds with Lipschitz boundary. We then combine this characterization with sampling inequalities in \cref{sec:interp} to derive uniform one-step bounds in terms of the fill distance of the states and of the delay vectors. In \cref{sec:bounds}, we further bound the multi-step error and show how it relates to state reconstruction if the states belonging to the data are available. In \cref{sec:numerics}, we validate these results numerically for the H\'enon map, the Duffing oscillator, and the Lorenz 63 system.

\section{Setting}\label{sec:setting}

\begin{figure}[ht!]
\centering
\begin{tikzpicture}[scale=0.72, declare function={PX(\x,\y)=9.0+1.19*\x-0.35*\y; PY(\x,\y)=0.84*\y+0.42*sin(70*\x)-0.1;}, every node/.style={font=\footnotesize}]
\draw[gray, fill=gray!8] (0,0) ellipse (3 and 1.95);
\draw[densely dashed, fill=gray!3] (0,0) ellipse (2.45 and 1.5);
\draw[fill=white] (0,0) ellipse (1.9 and 1.1);
\draw[blue, fill=blue!15] (0,0) ellipse (1 and 0.55);
\draw[red!80!black, densely dashed, rotate around={20:(0.35,-0.25)}] (0.35,-0.25) ellipse (1.35 and 0.38);
\node at (-2.72,0) {$\Omega$};
\node at (-2.17,0) {$V$};
\node at (0,0.82) {$\Omega_Y$};
\node[blue] at (-0.35,0.25) {$\Omega_X$};
\draw[red!80!black] (1.2,0.06) -- (2.6,-1.55) node[right] {$\varphi(\overline{\Omega_X})$};
\node at (-3,1.9) {State Space: $\R^d$};
\draw[->, thick] (3.1,0.9) to[bend left=20] node[above] {Delay map: $\Phi$} (5.9,0.9);
\begin{scope}
\clip plot[domain=0:360, samples=90, variable=\t] ({PX(2.45*cos(\t),1.5*sin(\t))},{PY(2.45*cos(\t),1.5*sin(\t))}) -- cycle;
\fill[gray!8] (5,-3) rectangle (13,3);
\foreach \c in {-2,-1,0,1,2} \draw[gray!60, thin] plot[domain=-1.6:1.6, samples=2, variable=\t] ({PX(\c,\t)},{PY(\c,\t)});
\foreach \c in {-1.2,-0.6,0,0.6,1.2} \draw[gray!60, thin] plot[domain=-2.6:2.6, samples=30, variable=\t] ({PX(\t,\c)},{PY(\t,\c)});
\end{scope}
\draw[densely dashed] plot[domain=0:360, samples=90, variable=\t] ({PX(2.45*cos(\t),1.5*sin(\t))},{PY(2.45*cos(\t),1.5*sin(\t))}) -- cycle;
\draw[fill=white, fill opacity=0.7] plot[domain=0:360, samples=90, variable=\t] ({PX(1.9*cos(\t),1.1*sin(\t))},{PY(1.9*cos(\t),1.1*sin(\t))}) -- cycle;
\draw[blue, fill=blue!15] plot[domain=0:360, samples=90, variable=\t] ({PX(cos(\t),0.55*sin(\t))},{PY(cos(\t),0.55*sin(\t))}) -- cycle;
\draw[blue] ({PX(0.4,0.1)},{PY(0.4,0.1)}) -- (8.6,-2.05) node[below] {$\calZ_X = \Phi(\Omega_X)$};
\draw ({PX(1.5,-0.25)},{PY(1.5,-0.25)}) -- (12.0,-1.6) node[below] {$\calZ_Y = \Phi(\Omega_Y)$};
\draw ({PX(-2.1,0.3)},{PY(-2.1,0.3)}) -- (6.0,-2.5) node[left] {Submanifold: $\Phi(V)$};
\node at (10,1.9) {Embedding Space: $\R^\delays$};
\end{tikzpicture}
\caption{The sets of \cref{ass:delay}. Left: state space with $\overline{\Omega_X}\subset\Omega_Y$, $\varphi(\overline{\Omega_X})\subset\Omega_Y$ and $\overline{\Omega_Y}\subset V\subset\Omega$. Right: delay sets contained in the $d$-dimensional image of the delay map $\Phi(V) \subset \mathbb{R}^\delays$.}\label{fig:sets}
\end{figure}
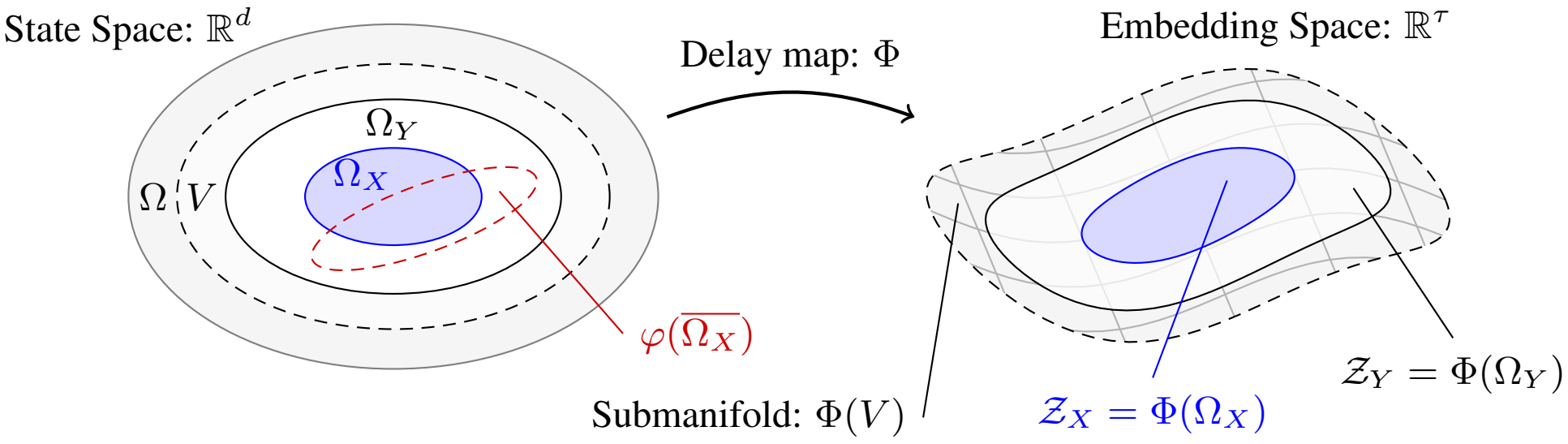

On an open domain $\Omega\subset\R^d$, we consider the discrete-time dynamical system
\begin{equation}
\label{eq:system}
x_{k+1} = \varphi(x_k),\qquad y_k = \eta(x_k),\qquad k\in\N_0,
\end{equation}
with state $x_k\in\Omega$, scalar measurement output $y_k\in\R$, dynamics $\varphi : \Omega\to\Omega$ and measurement function $\eta : \Omega\to\R$. Given a number $\delays\in \N$ of delays, the delay map for the system \eqref{eq:system} is defined by
\begin{equation}\label{eq:delay_map}
\Phi : \Omega\to\R^\delays,\qquad \Phi(x) := \big(\eta(x),\,\eta(\varphi^{-1}(x)),\,\ldots,\,\eta(\varphi^{-(\delays-1)}(x))\big) \,,
\end{equation}
assigning to a state the window of the $\delays$ most recent outputs of its trajectory. In particular, this gives $\Phi(x_k) = (y_k,y_{k-1},\ldots,y_{k-\delays+1})$ for $k\ge \delays-1$. We are interested in approximating the dynamics on a bounded domain $\Omega_X \subset \Omega$. Since $\Omega_X$ need not be positively invariant under $\varphi$, we introduce a larger domain $\Omega_Y$ containing both $\overline{\Omega}_X$ and $\varphi(\overline{\Omega}_X)$, and require that the delay map embed $\overline{\Omega}_Y$ into the delay space. This ensures that both the initial and subsequent states can be uniquely represented in delay coordinates. The corresponding sets are illustrated in \cref{fig:sets}.

\begin{assumption}[Dynamics and delay map]\label{ass:delay}
\leavevmode
\begin{enumerate}[label=(A\arabic*)]
\item $\varphi : \Omega\to\Omega$ is a $C^m$-diffeomorphism and $\eta\in C^m(\Omega)$ for some $m \geq 1$.
\item $\Omega_X$ and $\Omega_Y$ are bounded Lipschitz domains with $\overline{\Omega_X} \cup \varphi(\overline{\Omega_X})\subset\Omega_Y$ and $\overline{\Omega_Y}\subset\Omega$.
\item $\delays>d$, and $\Phi$ is an injective immersion on an open set $V$ with $\overline{\Omega_Y}\subset V\subset\Omega$.
\end{enumerate}
\end{assumption}

The injective immersion property of condition (A3) means that $\Phi$ is injective on $V$ and $D\Phi(x)\in\R^{\delays\times d}$ has rank $d$ for every $x\in V$. This is an observability condition, cf.\ \cite[Chapter~6]{Sont98}. Indeed, up to composition with the diffeomorphism $\varphi^{-(\delays-1)}$ and reversal of the entries, $\Phi$ coincides with the observability map $x\mapsto(\eta(x),\eta(\varphi(x)),\ldots,\eta(\varphi^{\delays-1}(x)))$, which assigns to an initial state its first $\delays$ outputs. Injectivity of $\Phi$ ensures that $\delays$ consecutive observations uniquely determine the state in $V$, and the immersion property is the observability rank condition for the first $\delays$ outputs, which ensures that nearby states are distinguishable. We refer to \cite[Section~6.4]{Sont98} and \cite{HermKren77} for continuous-time and \cite{Nijm82} for discrete-time systems. For linear systems, $\varphi(x) = Ax$ and $\eta(x) = c^\top x$, both properties reduce to Kalman's rank condition, cf.\ \cite[Theorem~23]{Sont98}.

Sufficient conditions for (A3) are provided by embedding theorems. Takens' theorem \cite[Theorem~1]{Take81} shows that, on a compact manifold of dimension $d$, the delay map with $2d+1$ delays is an embedding for generic pairs $(\varphi,\eta)$ in the topological sense. Its prevalence version \cite[Theorem~2.7]{SaueYork91}, applied to $\varphi^{-1}$, shows that (A3) holds for generic outputs $\eta$ in the sense of prevalence if $\delays>2d$, up to technical conditions on the periodic points of $\varphi$. A result of the same type in control theory states that, for generic continuous-time systems on a $d$-dimensional manifold, $2d+1$ samples of the output suffice for observability \cite{Aeye81}. 

\subsection{Delay dynamics} Let $\calZ_X := \Phi(\Omega_X)$ and $\calZ_Y := \Phi(\Omega_Y)$ denote the delay sets associated to $\Omega_X$ and $\Omega_Y$, respectively, cf.\ \cref{fig:sets}. Since $\Phi$ is an injective immersion by (A3) and a homeomorphism of $\overline{\Omega_Y}$ onto its image, these sets are $d$-dimensional embedded submanifolds of $\mathbb{R}^\delays$ with $\overline{\calZ}_X = \Phi(\overline{\Omega}_X)$.\par

The delay map composed with the dynamics is governed by a shift operation,
\begin{equation}\label{eq:shift}
\Phi(\varphi(x)) = \big(\eta(\varphi(x)),\,\Phi(x)_1,\,\ldots,\,\Phi(x)_{\delays-1}\big), \qquad x\in\Omega_X \,.
\end{equation}
By (A2) and (A3), we have that the maps
\begin{equation}\label{eq:gamma_psi}
\tilde{\eta} := \eta\circ\varphi\circ\Phi^{-1} : \overline{\calZ_X}\to\R,\qquad \tilde{\varphi} := \Phi\circ\varphi\circ\Phi^{-1} : \overline{\calZ_X}\to\calZ_Y,
\end{equation}
are well defined. In particular, $\tilde{\varphi}\circ\Phi = \Phi\circ\varphi$ on $\overline{\Omega_X}$, and \eqref{eq:shift} yields
\begin{equation}\label{eq:psi_shift}
\tilde{\varphi}(z) = \big(\tilde{\eta}(z),z_1,\ldots,z_{\delays-1}\big),\qquad z\in \overline{\calZ_X}.
\end{equation}
Along a trajectory $x_{k+1} = \varphi(x_k)$ contained in $\overline{\Omega_X}$, the delay vectors $z_k := \Phi(x_k) = (y_k,\ldots,y_{k-\delays+1})$, $k\ge \delays-1$, evolve according to
\begin{equation}\label{eq:delay_system}
z_{k+1} = \tilde{\varphi}(z_k),\qquad\text{i.e.,}\qquad y_{k+1} = \tilde{\eta}\big(y_k,y_{k-1},\ldots,y_{k-\delays+1}\big).
\end{equation}
The outputs therefore obey a nonlinear autoregressive recursion of order $\delays$. Since all components of $\tilde{\varphi}$ except the first one are known, approximating the dynamics reduces to approximating the scalar map $\tilde{\eta}$. This forms the basis for the approximation method which we analyze in this work. 

\subsection{Data} We consider data consisting of $M$ windows of $\delays+1$ consecutive outputs along trajectories through states $x_\ell\in\overline{\Omega_X}$, that is
\begin{equation*}
w_\ell = (w_\ell^0,\ldots,w_\ell^\delays) := \big(\eta(\varphi^{-(\delays-1)}(x_\ell)),\ldots,\eta(x_\ell),\eta(\varphi(x_\ell))\big),\qquad \ell = 1,\ldots,M,
\end{equation*}
e.g., all windows of measured trajectories for which the state at the time of the output $w_\ell^{\delays-1}$ lies in $\overline{\Omega_X}$. We write the delay vector and the subsequent output as
\begin{equation}\label{eq:data}
z_\ell := (w_\ell^{\delays-1},\ldots,w_\ell^0) = \Phi(x_\ell)\in \overline{\calZ_X},\qquad y_\ell^+ := w_\ell^\delays= \tilde{\eta}(z_\ell),
\end{equation}
for each window. We assume that $z_1,\ldots,z_M$ are pairwise distinct, which by injectivity of $\Phi$ is equivalent to $x_1,\ldots,x_M$ being pairwise distinct. Along a single trajectory, consecutive windows overlap in $\delays$ entries, so $L$ consecutive outputs provide $L-\delays$ windows. The density of the data sets $\calX := \{x_1,\ldots,x_M\}$ and $Z := \{z_1,\ldots,z_M\}$ is measured by the fill distances
\begin{equation}\label{eq:fill}
h_\calX := \sup_{x\in\Omega_X}\min_{\ell = 1,\ldots,M}\|x-x_\ell\|,\qquad h_Z := \sup_{z\in\calZ_X}\min_{\ell = 1,\ldots,M}\|z-z_\ell\|,
\end{equation}
in the state space and relative to the delay set, respectively. The supremum in $h_Z$ is taken over the lower-dimensional set $\calZ_X$ only, since a fill distance over an open neighborhood of the Lebesgue null set $\calZ_X$ in $\R^\delays$ would not tend to zero. 

\subsection{Kernel model} Our approximation of the output map \eqref{eq:gamma_psi} is based on a kernel method in delay coordinates. We will use the following assumption on the kernels under consideration.
\begin{assumption}[Kernel]\label{ass:kernel}
The kernel $k:\R^\delays\times\R^\delays\to\R$ is of the form $k(z,z') = k_0(z-z')$ with $k_0\in C(\R^\delays)\cap L^1(\R^\delays)$, it is strictly positive definite\footnote{A symmetric kernel $\kappa : S\times S\to\R$ on a set $S$ is called strictly positive definite if the matrix $(\kappa(s_i,s_j))_{i,j=1}^n$ is positive definite for all $n\in\N$ and all pairwise distinct $s_1,\ldots,s_n\in S$.}, and there are $r>\delays/2$ and $0<c_1\le c_2$ with  $c_1(1+\|\xi\|^2)^{-r}\le\widehat{k_0}(\xi)\le c_2(1+\|\xi\|^2)^{-r}$ for $\xi\in\R^\delays$, where $\widehat{k_0}$ denotes the Fourier transform of $k_0$, normalized as in \cite[Definition~5.15]{Wend04}. Moreover, the smoothness index $m$ of (A1) satisfies $m\ge\lceil r\rceil$.
\end{assumption}

Under \cref{ass:kernel}, the native space $\calN_k(\R^\delays)$ of $k$ is the Sobolev space $H^r(\R^\delays)$ with equivalent norms \cite[Corollary~10.13]{Wend04}. Prominent examples are the Wendland kernels of smoothness $\ell\in\N_0$, which satisfy the Fourier bounds of \cref{ass:kernel} with $r = \frac{\delays+1}{2}+\ell$ if $\delays\ge3$ or $\ell\ge1$, and the Mat\'ern kernels with parameter $\mu>0$, which satisfy them with $r = \mu+\frac \delays2$, cf.\ \cref{cor:kernels} below. \par

Here and below, $H^r(U)$ denotes the fractional Sobolev space of order $r\ge0$ on $U = \R^p$ or on a bounded Lipschitz domain $U\subset\R^p$. In the latter case, $H^r(U)$ consists of the restrictions of functions in $H^r(\R^p)$ to $U$ and is equipped with the quotient norm $\|u\|_{H^r(U)} := \inf\{\|v\|_{H^r(\R^p)} : v|_U = u\}$, cf.\ \cite{Rych99}. We equip $C(K)$ with the supremum norm whenever $K$ is compact, and set
\begin{equation*}
s := r-\frac{\delays-d}{2}>\frac d2 \,.
\end{equation*}
The Gram matrix $\bbK_Z := (k(z_\ell,z_{\ell'}))_{\ell,\ell'=1}^M$ is invertible since $k$ is strictly positive definite and the centers are pairwise distinct. For a function $g$ on $\overline{\calZ_X}$, we denote by
\begin{equation}\label{eq:SZ}
(S_Zg)(z) := \sum_{\ell=1}^M\alpha_\ell\,k(z_\ell,z),\qquad \alpha := \bbK_Z^{-1}\big(g(z_\ell)\big)_{\ell=1}^M,\qquad z\in\R^\delays,
\end{equation}
its kernel interpolant at the centers $z_\ell$. 
We use the same notation componentwise for vector-valued $g$. The approximated output map $\tilde{\eta}_h:\R^\delays\to\R$ and the approximated dynamics map $\tilde{\varphi}_h:\R^\delays\to\R^\delays$ in delay coordinates are denoted
\begin{equation}\label{eq:model}
\tilde{\eta}_h := \sum_{\ell=1}^M\alpha_\ell\,k(z_\ell,\cdot),\quad \alpha := \bbK_Z^{-1}\big(y_\ell^+\big)_{\ell=1}^M,\quad \tilde{\varphi}_h(z) := \big(\tilde{\eta}_h(z),z_1,\ldots,z_{\delays-1}\big).
\end{equation}
In other words, $\tilde{\eta}_h$ is the kernel interpolant of the next output as a function of the last $\delays$ outputs, and the kernel model in delay coordinates is the discrete-time system
\begin{equation}\label{eq:learned_system}
\widehat z_{k+1} = \tilde{\varphi}_h(\widehat z_k),\qquad k\ge \delays-1,\qquad \widehat z_{\delays-1} := (y_{\delays-1},\ldots,y_0),
\end{equation}
which is initialized with a window of $\delays$ measured outputs. Since $\tilde{\varphi}_h$ shifts the entries of a delay vector and prepends the predicted output, we have $\widehat z_k = (\widehat y_k,\ldots,\widehat y_{k-\delays+1})$ with $\widehat y_k := y_k$ for $k = 0,\ldots,\delays-1$ and
\begin{equation}
\label{eq:measurement_approx_recursion}
\widehat y_{k+1} = \tilde{\eta}_h\big(\widehat y_k,\widehat y_{k-1},\ldots,\widehat y_{k-\delays+1}\big),\qquad k\ge \delays-1.
\end{equation}
This model is an approximation of the nonlinear autoregressive recursion \eqref{eq:delay_system} that can be assembled without state data by solving one linear system with the matrix $\bbK_Z$ and windows of output measurements. Since $\tilde{\varphi}_h$ is defined on all of $\R^\delays$, the surrogate \eqref{eq:learned_system} can be iterated even if $\widehat z_k$ leaves the delay set. \par

By \eqref{eq:data}, the values $y_\ell^+ = \tilde{\eta}(z_\ell)$ are samples of $\tilde{\eta}$, so that $\tilde{\eta}_h = S_Z\tilde{\eta}$ is the kernel interpolant of $\tilde{\eta}$. To analyze the error $\tilde{\eta}-\tilde{\eta}_h$ on the delay set $\calZ_X$, we transfer it to the state domain using the pullback of $k$ under $\Phi$, resulting in the \emph{delay kernel}
\begin{equation}\label{eq:delay_kernel}
k_\Phi(x,x') := k\big(\Phi(x),\Phi(x')\big),\qquad x,x'\in V \,.
\end{equation}
Its native space on a domain $U\subset V$ is denoted $\calN_\Phi(U)$. Since the Gram matrix of $k_\Phi$ at $\calX$ is $\big(k(\Phi(x_\ell),\Phi(x_{\ell'}))\big)_{\ell,\ell'} = \bbK_Z$, the corresponding interpolation operator on the state domain is given by
\begin{equation*}
S_{\calX}[u](x) = \sum_{\ell = 1}^M \beta_\ell k_\Phi(x_\ell, x) \,, \qquad \beta := \bbK_Z^{-1}(u(x_\ell))_{\ell=1}^M \,.
\end{equation*}
By the reproducing property, $S_\calX$ and $S_Z$ are orthogonal projections in $\calN_\Phi(\Omega_X)$ and $\calN_k(\calZ_X)$ respectively onto the spans of the corresponding kernel translates. Due to the conjugacy relation 
\begin{equation}
\label{eq:conjugacy_relation}
    \tilde{\eta}\circ\Phi = \eta\circ\varphi \quad \text{on } \overline{\Omega_X} 
\end{equation}
we have that $\tilde{\eta}_h \circ \Phi = (S_Z \tilde \eta) \circ \Phi = S_{\calX}(\eta \circ \varphi)$ and consequently
\begin{equation*}
\sup_{z \in \mathcal{Z}_X} |\tilde\eta(z) - \tilde\eta_h(z)| = \sup_{x \in \Omega_X}|(\eta \circ \varphi)(x) - S_{\calX}[\eta \circ \varphi](x)|\,.
\end{equation*}
The prediction error in delay coordinates therefore coincides with an interpolation error on the state domain, for which sampling inequalities are available once the native space $\calN_\Phi(\Omega_X)$ is known.

\section{The native space of the delay kernel}
\label{sec:native}
The preceding section reduces the analysis of the prediction error in delay coordinates to that of a kernel interpolation problem on the state domain. In order to apply Sobolev sampling inequalities to this problem, we first characterize the native space of the delay kernel \eqref{eq:delay_kernel} in the following more general setting.

\begin{theorem}[Native space of the delay kernel]
\label{thm:native}
Let $U \subset \mathbb{R}^d$ be a bounded Lipschitz domain and $\delays> d$. Suppose that $\Phi: V \to \mathbb{R}^\delays$ is a $C^m$ injective immersion on an open neighborhood $V$ of $\overline U$, and that $\mathcal{N}_k(\mathbb{R}^\delays) = H^r(\R^\delays)$ with equivalent norms, where $r > \delays/2$ and $m \geq \lceil r\rceil$. Then the pullback kernel $k_\Phi$, defined as in \eqref{eq:delay_kernel}, has the native space
\begin{equation}
\mathcal{N}_\Phi(U) = H^s(U) \,,
\end{equation}
where $s = r - (\delays-d)/2 > d/2$, with equivalent norms.  
\end{theorem}
The loss of $(\delays -d)/2$ derivatives in \cref{thm:native} is consistent with the native space characterization for kernels restricted to smooth compact embedded submanifolds $\mathcal M\subset\R^\delays$ \cite[Theorem~5]{FuseWrig12} and the Sobolev trace estimates for submanifolds with boundary \cite[Lemma~5.1]{HangRiegWrig26}, cf.\ also \cite[Section~5.3]{HangRiegWrig26} for the native spaces of restricted Mat\'ern and surface spline kernels. Here, we establish the corresponding characterization under finite regularity assumptions on the embedding and allow for Lipschitz boundaries on the state domain.

We briefly specialize \cref{thm:native} to two common classes of kernels of finite smoothness. We denote by $\phi_{\delays,\ell}$ the Wendland function of smoothness $\ell\in\N_0$ on $\R^\delays$, cf.\ \cite[Section~9.4]{Wend04}, and by $\kappa_\mu(r) := 2^{1-\mu}\Gamma(\mu)^{-1}r^\mu K_\mu(r)$, $r\ge0$, the Mat\'ern function with parameter $\mu>0$, where $K_\mu$ is the modified Bessel function of the second kind.
\begin{corollary}[Wendland and Mat\'ern kernels]\label{cor:kernels}
Let $U\subset\R^d$ be a bounded Lipschitz domain, $\delays>d$, $\rho>0$, and let $\Phi : V\to\R^\delays$ be a $C^m$ injective immersion on an open neighborhood $V$ of $\overline U$.
\begin{enumerate}[(a)]
\item Let $\ell\in\N_0$, where $\delays\ge3$ if $\ell = 0$, let $k(z,z') = \phi_{\delays,\ell}(\|z-z'\|/\rho)$, $r := \frac{\delays+1}{2}+\ell$, and $m\ge\lceil r\rceil$. Then $\calN_\Phi(U) = H^s(U)$ with equivalent norms and $s = \frac{d+1}{2}+\ell$.
\item Let $\mu>0$, $k(z,z') = \kappa_\mu(\|z-z'\|/\rho)$, $r := \mu+\frac \delays2$, and $m\ge\lceil r\rceil$. Then $\calN_\Phi(U) = H^s(U)$ with equivalent norms and $s = \mu+\frac d2$.
\end{enumerate}
\end{corollary}

\begin{proof}
In both cases, it suffices to show that $\calN_k(\R^\delays) = H^r(\R^\delays)$ with equivalent norms, since then \cref{thm:native} yields the assertion with $s = r-\frac{\delays-d}{2}$. For $\rho = 1$, this holds in (a) by \cite[Theorems~9.13 and 10.35]{Wend04}, cf.\ also \cite[Theorem~4.1]{KoehPhil25}. In (b), the Fourier transform of $\kappa_\mu(\|\cdot\|)$ is a positive multiple of $(1+\|\xi\|^2)^{-(\mu+\delays/2)}$, cf.\ \cite[Section~5]{FuseWrig12}, so that \cref{ass:kernel} holds with $r = \mu+\frac \delays2$, and the assertion follows from \cite[Corollary~10.13]{Wend04}. Finally, the Fourier transform of $k_0(\cdot/\rho)$ is $\rho^\delays\widehat{k_0}(\rho\,\cdot)$, and $(1+\rho^2\|\xi\|^2)^{-r}$ is bounded from above and below by positive multiples of $(1+\|\xi\|^2)^{-r}$ with constants depending on $\rho$. This yields the assertion.
\end{proof}
Importantly, in both cases, the Sobolev order $s$ of the native space of the delay kernel does not depend on the number $\delays$ of delays. In fact, it coincides with the Sobolev order of the native space of the Wendland kernel $\phi_{d,\ell}$, if $d\ge3$ or $\ell\ge1$, and of the Mat\'ern kernel $\kappa_\mu$ on $\R^d$, respectively. The dependence on $\delays$ only enters the constants of the norm equivalence and the required regularity on the delay map $\Phi$.

\subsection{Auxiliary results}\label{subsec:aux}

The proof of \cref{thm:native} relies on the following known results. Throughout, we write $\simeq$ to denote equivalence up to positive constants independent of the function under consideration. For sets $A,B \subset \mathbb{R}^p$, we write $A \Subset B$ if $\overline{A}$ is compact and contained in $B$. \par
\vspace{0.1cm}

\begin{enumerate}[label=(\roman*), ref=(\roman*), wide=0pt]
\item\label{aux:pullback}(\emph{Pullback kernels}). For a map $\Theta: S \to \mathbb{R}^\delays$, the pullback theorem \cite[Theorem~5.7]{PaulRagh16} identifies the native space of $k_\Theta = k(\Theta(\cdot), \Theta(\cdot))$ as 
\begin{equation}\label{eq:pullback_general}
\calN_{\Theta}(S) = \{G\circ\Theta : G\in\calN_k(\R^\delays)\} \,, \qquad \|f\|_{\calN_{\Theta}(S)} = \min_{G\circ\Theta = f} \|G\|_{\calN_k(\R^\delays)}.
\end{equation}
Under the hypotheses of \cref{thm:native}, this gives
\begin{equation}
\label{eq:pullback}
\calN_{\Phi}(U) = \{(g\circ \Phi)|_U \,:\, g \in H^r(\mathbb{R}^\delays)\}\,, \quad \|f\|_{\calN_{\Phi}(U)} \simeq  \!\!
\min_{{g \in H^r(\mathbb{R}^\delays),g \circ \Phi|_U = f}}
\|g\|_{H^{r}(\mathbb{R}^\delays)} \,.
\end{equation}
Since $r > \delays/2$, the pullback can be defined using the continuous representatives.\par
\vspace{0.1cm}

\item\label{aux:extension}(\emph{Extension and restriction}). For a bounded Lipschitz domain $A\subset\R^p$ and $r\ge0$, there is a bounded linear extension operator $E_A : H^r(A)\to H^r(\R^p)$ with $(E_Au)|_A = u \,,$ cf.\ \cite{Rych99}. Restriction from $H^r(\R^p)$ to $H^r(A)$ is also bounded.\par
\vspace{0.1cm}

\item\label{aux:composition}(\emph{Composition}). Let $A,B\subset\R^p$ be bounded Lipschitz domains and let $\Theta: A \to B$ be a $C^1$-diffeomorphism. If $m>p/2$, $\Theta\in C_b^m(A;\R^p)$, and $\inf_A|\det D\Theta|>0$, then
\begin{equation}
\label{eq:bounded_composition}
\mathcal{C}_\Theta : H^r(B) \to  H^r(A)\,, \qquad  \mathcal{C}_\Theta g := g\circ\Theta 
\end{equation}
is bounded for $0 \leq r \leq m$ \cite[Theorem~4.2]{KoehPhil25}. \par
\vspace{0.1cm}

\item\label{aux:localization}(\emph{Localization}). For $A$ as in \ref{aux:extension}, $u \in H^r(A)$, and $\chi \in C^\infty_c(A)$, the extension of $\chi u$ by zero satisfies $\norm{\chi u}_{H^r(\mathbb{R}^p)} \leq C \norm{u}_{H^r(A)}$ since it coincides with $\chi E_A[u]$ and multiplication by $\chi$ is bounded on $H^r(\R^p)$.\par
\end{enumerate}

By \ref{aux:pullback}, it will suffice to establish that the pullback operator
\begin{equation*}
\mathcal{C}_\Phi: H^r(\mathbb{R}^\delays) \to H^s(U) \,, \qquad \mathcal{C}_\Phi(g) = (g \circ \Phi)\vert_U \,
\end{equation*}
is bounded and admits a bounded linear right inverse. The following trace lemma provides both properties for a canonical embedding $x \mapsto (x, 0)$. 

\begin{lemma}[Cylindrical Trace]
\label{lem:traceslice}
Let $D\subset\R^d$ and $E \subset \R^{\delays-d}$ be bounded open balls, with $\delays> d$ and $E$ centred at zero, and set $Q = D \times E$. If $r > \delays/2$ and $s = r - (\delays-d)/2$, then the trace operator 
\begin{equation*}
T: H^r(Q) \to H^s(D) \,, \qquad T[g] = g( \cdot, 0)
\end{equation*}
is bounded and admits a bounded linear right inverse. Consequently,
\begin{equation}
\left\{g(\cdot, 0)\vert_{D} \,:\, g \in H^r(Q) \right\} = H^s(D) \,, \quad \norm{f}_{H^s(D)} \simeq \min_{g \in H^r(Q)\,:\,T[g] = f} \norm{g}_{H^r(Q)} \,.
\end{equation}
\end{lemma}

\begin{proof}
By the flat Sobolev trace theorem, the restriction $\operatorname{tr}[G] = G(\cdot,0)$, is bounded and has a bounded linear right inverse $L$, which is obtained by iterating a codimension-one extension operator, cf.\ \cite[Section~2.3]{FuseWrig12} and the references therein. Since $r>\delays/2$, this trace agrees with the pointwise restriction of the continuous representative. Moreover, $Q$ is convex and hence a bounded Lipschitz domain by \cite[Corollary~1.2.2.3]{Gris85}, so that the extension operator $E_Q$ of (ii) is available. For $g\in H^r(Q)$, we have $T[g] = \operatorname{tr}[E_Qg]|_D$, which does not depend on the extension, and $\norm{T[g]}_{H^s(D)}\le C\norm{E_Qg}_{H^r(\R^\delays)}\le C\norm{g}_{H^r(Q)}$. Conversely, $R[f] := L[E_D f]|_Q$ satisfies $\norm{R[f]}_{H^r(Q)}\le C\norm{f}_{H^s(D)}$ and $T[R[f]] = (\operatorname{tr}LE_D f)|_D = f$ for $f\in H^s(D)$. Norm equivalence follows from the bounds on $T$ and $R$, and the minimum is attained, since $\{g : T[g] = f\}$ is a nonempty, closed and affine subset of the Hilbert space $H^r(Q)$.
\end{proof}

\subsection{Slice charts}
To apply \cref{lem:traceslice} to the pullback with $\Phi$, we construct local coordinates in which the embedded image of the state domain coincides with a flat slice. We additionally require that the coordinate chart functions $\Psi$ satisfy $\Psi(x,0) = \Phi(x)$ so that $g \circ \Psi(x,0) = g(\Phi(x))$. The following version of the local slice criterion \cite[Theorem 5.8]{lee2013smooth} provides the required finite atlas.

\begin{lemma}[Adapted slice atlas]\label{lem:slice}
Let $U \Subset V \subset \mathbb{R}^d$ be open, and let $\Phi \in C^m(V,\mathbb{R}^\delays)$ be an injective immersion, where $m \geq 1$ and $\delays> d$. Then there exist finitely many $C^m$-diffeomorphisms 
\begin{equation}
\Psi_{a}: Q_{a} := D_{a} \times E_{a} \to O_a \subset \mathbb{R}^\delays \,, \qquad a = 1, \dots , N  \,,
\end{equation}
where $D_{a} \Subset V$ and $E_a \subset \mathbb{R}^{\delays-d}$ are open balls, with $E_a$ centered at the origin such that the collections $D_a$ and $O_a$ cover $\overline{U}$ and $\Phi(\overline{U})$ respectively. Moreover, 
\begin{equation}
\begin{aligned}
\label{slice_chart_lemma_properties}
\Psi_a(x,0) &= \Phi(x) \,, \quad x \in D_{a} \,,
\\
\Psi^{-1}_{a}(\Phi(\overline{U}) \cap O_{a}) &= \left(\overline{U} \cap D_{a}\right) \times \{0\} \,.
\end{aligned}
\end{equation}
The sets $O_a, Q_a$ are bounded Lipschitz domains, and each $\Psi_a$ extends to a $C^m$ diffeomorphism on an open neighbourhood of $\overline{Q}_a$.
\end{lemma}
\begin{proof}
Fix $x_0 \in \overline{U}$. Since $\Phi$ is an immersion, we can choose a matrix $B \in \R^{\delays \times(\delays - d)}$ whose columns span a complement of $\operatorname{ran}(D\Phi(x_0))$. Define then 
\begin{equation*}
\Psi(x,w) := \Phi(x) + Bw \,.
\end{equation*}
This map is $C^m$, $\Psi(x,0) = \Phi(x)$, and the matrix
\begin{equation*}
D\Psi(x_0,0)  = \begin{bmatrix}
D\Phi(x_0) & B 
\end{bmatrix}
\end{equation*}
is invertible. Then using the inverse function theorem, there exist open balls $D' \Subset V$ and $E' \subset \mathbb{R}^{\delays -d}$, centered at $x_0$ and the origin, such that $\Psi$ is a $C^m$ diffeomorphism of the product $D' \times E'$ onto its image. \par

By injectivity of $\Phi$, the compact set $\Phi(\overline{U}\setminus D')$ does not contain $\Phi(x_0)$. Therefore, we can choose smaller balls $D \Subset D'$ and $E \Subset E'$ with the same centers such that $O := \Psi(D \times E)$ satisfies $O \cap \Phi(\overline{U}\setminus D') = \emptyset$. If $x \in \overline{U}$ and $\Phi(x) \in O$, then $x \in D'$ and $\Psi(x,0) = \Phi(x) = \Psi(x', w')$ for some $(x', w') \in D \times E$. Injectivity of $\Psi$ on $D' \times E'$ then implies that $(x,0) = (x', w')$, and therefore
\begin{equation*}
\Psi^{-1}\left( \Phi(\overline{U}) \cap O\right) = \left(\overline{U} \cap D \right) \times \{ 0\} \,.
\end{equation*}
Repeating this construction for $x_0 \in \overline{U}$ defines an open cover and by compactness, we can extract a finite subcover $\{D_a\}_{a = 1}^N$. Denoting the resulting diffeomorphisms $\Psi_a: Q_a \to O_a$, since $D_a \times E_a \Subset D_a' \times E_a'$ by construction, every $\Psi_a$ extends to a $C^m$ diffeomorphism on an open neighbourhood of $\overline{Q}_a$. Moreover, each $Q_a$ is a bounded convex domain, and hence Lipschitz. Its image $O_a = \Psi_a(Q_a)$ is also a bounded Lipschitz domain by \cite[Theorem 4.1]{HofmMitr07}.
\end{proof}

\subsection{Proof of \texorpdfstring{\cref{thm:native}}{Theorem 3.1}}\label{subsec:proof_native}

\begin{proof} Let $\Psi_a : Q_a \to O_a$ with $a = 1, \ldots, N$, be the charts of \cref{lem:slice}. Since the balls $D_a$ cover $\overline{U}$ we can choose a partition of unity defined by $\chi_a \in C^\infty_c(D_a)$ such that $\sum_a \chi_a = 1$ on a neighbourhood of $\overline{U}$. Moreover, since the charts extend to $C^m$ diffeomorphisms on neighbourhoods of $\overline{Q}_a$, both $\Psi_a$ and $\Psi_a^{-1}$ satisfy the hypotheses of \ref{aux:composition} by compactness of the closures of the chart domains and $m \geq \lceil r \rceil > \delays/2$. \par

Let $g \in H^r(\R^\delays)$. By construction of the charts, by \cref{lem:traceslice} and \ref{aux:composition} we get
\begin{equation*}
\norm{g \circ \Phi}_{H^s(D_a)} = \norm{T(g \circ \Psi_a)}_{H^s(D_a)} \leq C \norm{g \circ \Psi_a}_{H^r(Q_a)} \leq C \norm{g}_{H^r(\R^\delays)} \,. 
\end{equation*}
Extending the localized functions $\chi_a(g \circ \Phi)$ by zero and using \ref{aux:localization}, it follows that
\begin{equation*}
\norm{g \circ \Phi}_{H^s(U)} \leq \sum_a \norm{\chi_a(g \circ \Phi)}_{H^s(\R^d)} \leq C\sum_a \norm{g \circ \Phi}_{H^s(D_a)} \leq C \norm{g}_{H^r(\R^\delays)} \,.
\end{equation*}
For $f \in \calN_{\Phi}(U)$, minimizing over all such $g$ satisfying $g \circ \Phi = f$ on $U$ and applying \eqref{eq:pullback}, we get $\norm{f}_{H^s(U)} \leq C \norm{f}_{\calN_\Phi(U)}$.\par

Conversely, suppose that $f \in H^s(U)$ and set $f_a := \chi_a E_U [f]$. By \cref{lem:traceslice}, there exists a $F_a \in H^r(Q_a)$ with $F_a(\cdot, 0) = f_a$ on $D_a$ and 
\begin{equation*}
\norm{F_a}_{H^r(Q_a)} \leq C \norm{f_a}_{H^s(D_a)} \leq C \norm{f}_{H^s(U)} \,.
\end{equation*}
Then take $\beta_a \in C^\infty_c(O_a)$ such that $\beta_a = 1$ on $\Phi(\operatorname{supp}(\chi_a))$ and define $g_a := \beta_a(F_a \circ \Psi^{-1}_a)$ on $O_a$ and extend it by zero to $\R^\delays$. Using \ref{aux:localization} and \ref{aux:composition}, we get that
\begin{equation*}
\norm{g_a}_{H^r(\R^\delays)} \leq C \norm{F_a \circ \Psi^{-1}_a}_{H^r(O_a)} \leq C \norm{F_a}_{H^r(Q_a)} \leq C \norm{f}_{H^s (U)}. 
\end{equation*}
Then note that for $x \in U \cap D_a$, we have that 
\begin{equation*}
g_a(\Phi(x)) = \beta_a(\Phi(x))F_a(x,0) = \beta_a(\Phi(x))f_a(x) = f_a(x) \,,
\end{equation*}
and for $x \in U \setminus D_a$, the slice property \eqref{slice_chart_lemma_properties} implies that $\Phi(x) \notin O_a$ so that both sides vanish. It follows then that for $g := \sum_a g_a$
\begin{equation*}
g \circ \Phi = \sum_a f_a = f \quad \text{on  } U \,, \qquad \norm{g}_{H^r(\R^\delays)} \leq C \norm{f}_{H^s(U)} \,.
\end{equation*}
By \eqref{eq:pullback}, it follows that $f \in \calN_\Phi(U)$ and $\norm{f}_{\calN_\Phi(U)} \leq C \norm{f}_{H^s(U)}$. 
\end{proof}

\section{Interpolation in delay coordinates}\label{sec:interp}

The native-space characterization of \cref{thm:native} allows us to derive Sobolev interpolation estimates for the delay kernel. To this end, we relate the interpolation operators associated to $k$ and $k_\Phi$ through the delay map and compare the fill distances in \eqref{eq:fill}, allowing the resulting bounds to be expressed in either coordinate system. \par

For a set $Z\subset\R^\delays$, let $\calN_k(Z)$ denote the native space of the restriction of $k$ to $Z\times Z$. By \eqref{eq:pullback_general} applied to the inclusion $Z\hookrightarrow\R^\delays$,
\begin{equation}\label{eq:native_delayset}
\calN_k(Z) = \{G|_Z : G\in\calN_k(\R^\delays)\},\qquad \|g\|_{\calN_k(Z)} = \min\{\|G\|_{\calN_k(\R^\delays)} : G|_Z = g\}.
\end{equation}
Since the functions in $\calN_k(\R^\delays)$ are continuous, every $g\in\calN_k(\calZ_X)$ extends uniquely to a continuous function on $\overline{\calZ_X}$, which we denote by the same symbol. In particular, $S_Zg$ is well defined for centers in $\overline{\calZ_X}$.

\begin{lemma}[Native space on the delay set]\label{lem:conjugacy}
Let \cref{ass:delay,ass:kernel} hold, let $U\in\{\Omega_X,\Omega_Y\}$, $\calZ := \Phi(U)$ and $\mathcal{C}_\Phi g := g\circ\Phi$. Then the following assertions hold.
\begin{enumerate}[(i)]
\item $\mathcal{C}_\Phi$ is an isometric isomorphism from $\calN_k(\calZ)$ onto $\calN_\Phi(U)$ and from $C(\overline{\calZ})$ onto $C(\overline U)$. In particular, $\calN_k(\calZ) = \{u\circ\Phi^{-1} : u\in H^s(U)\}$, and $\|g\|_{\calN_k(\calZ)}$ is equivalent to $\|g\circ\Phi\|_{H^s(U)}$.
\item $\mathcal{C}_\Phi S_Zg = S_\calX\mathcal{C}_\Phi g$ for every function $g : \overline{\calZ_X}\to\R$.
\end{enumerate}
\end{lemma}

\begin{proof}
(i): By \cref{ass:delay}, $\Phi$ is continuous and injective on the compact set $\overline U$, hence a homeomorphism onto $\Phi(\overline U)$, and $\Phi(\overline U) = \overline{\calZ}$ by compactness and continuity. Consequently, $g\mapsto g\circ\Phi$ is a bijection of $C(\overline{\calZ})$ onto $C(\overline U)$ which preserves the supremum norm. By \eqref{eq:pullback_general} applied to $\Theta = \Phi|_U$, we have that 
\begin{equation*}
\calN_\Phi(U) = \{G\circ\Phi : G\in\calN_k(\R^\delays)\}
\end{equation*}
with $\|f\|_{\calN_\Phi(U)} = \min\{\|G\|_{\calN_k(\R^\delays)} : G\circ\Phi = f\ \text{on}\ U\}$. Since $\Phi:U\to\calZ$ is bijective, $G\circ\Phi = g\circ\Phi$ on $U$ holds if and only if $G|_\calZ = g$. Together with \eqref{eq:native_delayset}, $\mathcal{C}_\Phi$ maps $\calN_k(\calZ)$ onto $\calN_\Phi(U)$, and the minima defining $\|\mathcal{C}_\Phi g\|_{\calN_\Phi(U)}$ and $\|g\|_{\calN_k(\calZ)}$ are taken over the same set. The description by $H^s(U)$ follows from \cref{thm:native}.

\smallskip\noindent(ii): Let $g : \overline{\calZ_X}\to\R$ and $\alpha := \bbK_Z^{-1}(g(z_\ell))_{\ell=1}^M$. Since $g(z_\ell) = (\mathcal{C}_\Phi g)(x_\ell)$, the coefficients of $S_\calX\mathcal{C}_\Phi g$ coincide with $\alpha$, and 
\begin{equation*}
(\mathcal{C}_\Phi S_Zg)(x) = \sum_\ell\alpha_\ell\,k(z_\ell,\Phi(x)) = \sum_\ell\alpha_\ell\,k_\Phi(x_\ell,x) = (S_\calX\mathcal{C}_\Phi g)(x)
\end{equation*}
for $x\in\overline{\Omega_X}$, establishing the claim.
\end{proof}

By \cref{lem:conjugacy}, interpolation errors on the delay set coincide with interpolation errors on the state domain, which are naturally bounded in terms of the fill distance $h_\calX$ of the states. Since the states are not observed, it is useful to instead consider bounds in terms of the fill distance $h_Z$ of the delay vectors \eqref{eq:fill}. The following lemma relates these two distances through global bi-Lipschitz constants of the delay map.

\begin{lemma}[Comparison of the fill distances]\label{lem:filldistances}
Let \cref{ass:delay} hold. Then there exist constants $0 < c_\Phi \leq L_\Phi < \infty$ such that 
\begin{equation*}
c_\Phi \norm{x - x'} \leq \|\Phi(x)-\Phi(x')\| \leq L_\Phi\norm{x - x'} \,, \qquad x, x' \in \overline{\Omega_X} \,.
\end{equation*}
Consequently, the fill distances \eqref{eq:fill} satisfy
\begin{equation}\label{eq:fill_equivalence}
L_\Phi^{-1}\,h_Z\ \le\ h_\calX\ \le\ c_\Phi^{-1}\,h_Z .
\end{equation}
Moreover, $c_\Phi\le\sigma_{\min}(D\Phi(x))$ and $\|D\Phi(x)\|\le L_\Phi$ for all $x\in\Omega_X$, where $\sigma_{\min}$ denotes the smallest singular value.
\end{lemma}

\begin{proof}
Since $\Phi$ is injective on $V$ and $D\Phi(x)$ is injective for every $x\in V$, the lower bound with some $c_\Phi>0$ follows from \cite[Theorem~2.1]{AlbeArro23}, applied to the compact set $\overline{\Omega_X}\subset V$. The upper bound holds since $\Phi\in C^1(V)$ is locally Lipschitz continuous and hence Lipschitz continuous on the compact set $\overline{\Omega_X}$, cf.\ \cite[Corollary~C.30 and Proposition~A.48(b)]{lee2013smooth}. For $x\in\Omega_X$ and $\|v\| = 1$, we have $x+tv\in\Omega_X$ for small $t>0$, and letting $t\to0$ in $c_\Phi\le\|\Phi(x+tv)-\Phi(x)\|/t\le L_\Phi$ yields $c_\Phi\le\|D\Phi(x)v\|\le L_\Phi$. Moreover, for $x\in\Omega_X$ and $z := \Phi(x)$, we have $\min_\ell\|z-z_\ell\|\le L_\Phi\min_\ell\|x-x_\ell\|$ and $\min_\ell\|x-x_\ell\|\le c_\Phi^{-1}\min_\ell\|z-z_\ell\|$. Taking the supremum over $x\in\Omega_X$ gives \eqref{eq:fill_equivalence}.
\end{proof}

Combining \cref{lem:conjugacy,lem:filldistances} with a sampling inequality on the state domain, we now obtain the main result of this section: uniform error bounds for kernel interpolation on the delay set in terms of both fill distances.

\begin{proposition}[Interpolation on the delay set]\label{prop:interp_delay}
Let \cref{ass:delay,ass:kernel} hold. Then there are $C,h_0>0$ such that, for all pairwise distinct centers $z_1,\ldots,z_M\in \overline{\calZ_X}$ and all $g\in\calN_k(\calZ_X)$,
\begin{align}
\sup_{z\in\calZ_X}\big|g(z)-(S_Zg)(z)\big| &\le C\,h_\calX^{\,s-\frac d2}\,\|g\circ\Phi\|_{H^s(\Omega_X)} &&\text{if } h_\calX\le h_0, \label{eq:interp_X}\\
\sup_{z\in\calZ_X}\big|g(z)-(S_Zg)(z)\big| &\le C\,c_\Phi^{-(r-\frac \delays2)}\,h_Z^{\,r-\frac \delays2}\,\|g\circ\Phi\|_{H^s(\Omega_X)} &&\text{if } h_Z\le c_\Phi h_0. \label{eq:interp_Z}
\end{align}
Both bounds have the same rate, since $s-\frac d2 = r-\frac \delays2$.
\end{proposition}

\begin{proof}
Let $u := \mathcal{C}_\Phi g-S_\calX\mathcal{C}_\Phi g$. By \cref{lem:conjugacy}, $u = \mathcal{C}_\Phi (g-S_Zg)\in\calN_\Phi(\Omega_X)$ and $\sup_{\calZ_X}|g-S_Zg| = \sup_{\Omega_X}|u|$. Since $u$ vanishes at the centers $x_\ell$ and $\Omega_X$ is a bounded Lipschitz domain, the sampling inequality \cite[Proposition~9]{FuseWrig12} on the compact set $\overline{\Omega_X}$ for the supremum norm, without derivatives and with the $H^s(\Omega_X)$-seminorm on the right-hand side, which is admissible since $s>\frac d2$, gives $h_0>0$ with
\begin{equation*}
    \|u\|_{C(\overline{\Omega_X})}\le C\,h_\calX^{\,s-d/2}\,\|u\|_{H^s(\Omega_X)}
\end{equation*}
if $h_\calX\le h_0$. By \cref{thm:native} and since $S_\calX$ is an orthogonal projection 
\[
\|u\|_{H^s(\Omega_X)}\le C\|u\|_{\calN_\Phi(\Omega_X)}\le C\|\mathcal{C}_\Phi g\|_{\calN_\Phi(\Omega_X)}\le C\|\mathcal{C}_\Phi g\|_{H^s(\Omega_X)},
\]
which yields \eqref{eq:interp_X}. If $h_Z\le c_\Phi h_0$, then $h_\calX\le c_\Phi^{-1}h_Z\le h_0$ by \eqref{eq:fill_equivalence}, so that \eqref{eq:interp_X} applies, and $h_\calX^{\,s-\frac d2}\le c_\Phi^{-(s-\frac d2)}h_Z^{\,s-\frac d2}$ together with $s-\frac d2 = r-\frac \delays2$ yields \eqref{eq:interp_Z}.
\end{proof}

Any $M$ points in $\overline{\Omega_X}$ satisfy $|\Omega_X|\le M\omega_dh_\calX^d$, where $\omega_d$ is the volume of the unit ball in $\R^d$, so that $h_\calX\ge cM^{-1/d}$. If the centers are quasi-uniform, i.e., $h_\calX$ is bounded by a fixed multiple of the separation distance $\frac12\min_{\ell\neq\ell'}\|x_\ell-x_{\ell'}\|$, then also $h_\calX\le CM^{-1/d}$ \cite[Proposition~14.1]{Wend04}, so that $h_\calX\simeq M^{-1/d}$, and $h_Z\simeq M^{-1/d}$ by \eqref{eq:fill_equivalence}. Hence, the rate $h^{s-d/2}$ corresponds to $M^{-(s-d/2)/d}$, where $s$ is the Sobolev order of the native space on the state domain. For the kernels of \cref{cor:kernels}, $s$ does not depend on $\delays$, which then only enters through the constants, cf.\ \cref{rem:filldist}. In this sense, the dimension dependence is governed by $d$ and not by $\delays$. For a fixed Sobolev order $r$ of the kernel on $\R^\delays$, in contrast, $s = r-(\delays-d)/2$ decreases with $\delays$.

\begin{remark}[Geometry of the delay set]\label{rem:filldist}
The geometry of the delay set enters through $c_\Phi$ and $L_\Phi$, cf.\ \cref{lem:filldistances}, and through the constant $C$ of \cref{prop:interp_delay}, which depends on the charts of \cref{lem:slice}, i.e., on the derivatives of $\Phi$ up to order $m$ and on how close $D\Phi$ is to losing its full column rank. If $d\ge2$ and $\varphi$ is the time-$\dt$ flow map of an ordinary differential equation, all rows of $D\Phi(x)$ converge to $\nabla\eta(x)^\top$ as $\dt\to0$, so that $c_\Phi\to0$, and for large lags and chaotic dynamics, $L_\Phi$ typically grows, cf.\ \cite[Section~6]{BartRitt26}. This is a known trade-off between redundancy and irrelevance as the sampling lag varies \cite{CasdEuba91,RoseColl94}.
\end{remark}

\section{Error bounds for the approximation of dynamical systems}\label{sec:bounds}

The kernel model \eqref{eq:model} approximates the delay embedding representation of the original dynamical system from observed output histories without requiring explicit  knowledge of the embedding map \eqref{eq:delay_map}. We can now use the interpolation estimates above to quantify the accuracy of this approximation. We first bound the one-step error of the kernel model \eqref{eq:model} in \cref{sec:onestep} and express it as a conjugacy defect of the original dynamical system. We then analyze the error propagation under iteration in \cref{sec:multistep}. In \cref{sec:state_learning}, we then apply these estimates to the case where the states belonging to the data are available, e.g., from simulations or laboratory experiments, while only outputs are available for the prediction. The same estimates yield a reconstruction of the state from delay vectors.

\subsection{One-step error}\label{sec:onestep}

We first bound the difference between the approximated map $\tilde{\varphi}_h$ and the exact delay dynamics $\tilde{\varphi}$ uniformly on $\calZ_X$. The shift property reduces this difference to the scalar interpolation error of $\tilde{\eta}_h$. 

\begin{theorem}[One-step error]\label{thm:onestep}
Let \cref{ass:delay,ass:kernel} hold and let $C,h_0$ be the constants of \cref{prop:interp_delay} and let $z_1,\ldots,z_M\in \overline{\calZ_X}$ be pairwise distinct. Then $\tilde\eta \in\calN_k(\calZ_X)$, $\tilde{\eta}_h = S_Z\tilde{\eta}$, and
\begin{equation}\label{eq:conjugacy_defect}
\sup_{x\in\Omega_X}\big\|\Phi(\varphi(x))-\tilde{\varphi}_h(\Phi(x))\big\| = \sup_{z\in\calZ_X}\|\tilde{\varphi}(z)-\tilde{\varphi}_h(z)\| = \sup_{z\in\calZ_X}|\tilde{\eta}(z)-\tilde{\eta}_h(z)|.
\end{equation}
Moreover,
\begin{align}
\sup_{z\in\calZ_X}\big|\tilde{\eta}(z)-\tilde{\eta}_h(z)\big| &\le C\,h_\calX^{\,s-\frac d2}\,\|\eta\circ\varphi\|_{H^s(\Omega_X)} &&\text{if } h_\calX\le h_0, \label{eq:onestep}
\\
\sup_{z\in\calZ_X}\big|\tilde{\eta}(z)-\tilde{\eta}_h(z)\big| &\le C\,c_\Phi^{-(r - \frac \delays2)} \,h_Z^{\,r-\frac \delays2}\,\|\eta\circ\varphi\|_{H^s(\Omega_X)} &&\text{if } h_Z\le c_\Phi h_0. \label{eq:onestep_Z}
\end{align}
\end{theorem}

\begin{proof}
By (A1), $\eta\circ\varphi$ is of class $C^m$ on the open set $\Omega$, which contains the compact set $\overline{\Omega_X}$ by (A2). Hence its derivatives up to order $m$ are bounded on $\Omega_X$, and since $\Omega_X$ is bounded, $\eta\circ\varphi\in H^m(\Omega_X)\subset H^s(\Omega_X)$, since $s<r\le m$. Moreover, $\tilde{\eta}\circ\Phi = \eta\circ\varphi$ on $\Omega_X$ by \eqref{eq:gamma_psi}, so $\tilde{\eta}\in\calN_k(\calZ_X)$ by \cref{lem:conjugacy}(i). By \eqref{eq:data}, $\tilde{\eta}(z_\ell) = y_\ell^+$, hence $\tilde{\eta}_h = S_Z\tilde{\eta}$ by \eqref{eq:SZ} and \eqref{eq:model}. Since $\tilde{\varphi}(z)$ and $\tilde{\varphi}_h(z)$ differ only in the first component by \eqref{eq:psi_shift}, the second identity in \eqref{eq:conjugacy_defect} holds, and the first one follows from $\tilde\varphi\circ\Phi = \Phi\circ\varphi$ on $\Omega_X$ and the bijectivity of $\Phi : \Omega_X\to\calZ_X$. Finally, \cref{prop:interp_delay} with $g = \tilde{\eta}$ yields \eqref{eq:onestep} and \eqref{eq:onestep_Z}. This yields the assertion.
\end{proof}
By \eqref{eq:conjugacy_defect}, the one-step error is a conjugacy defect, i.e., the approximated map satisfies the conjugacy relation $\tilde\varphi_h\circ\Phi = \Phi\circ\varphi$ on $\Omega_X$ up to the bounds \eqref{eq:onestep} and \eqref{eq:onestep_Z}. By \cref{cor:kernels}, for the Wendland kernel the rate is $\ell+\frac12$ since $s-\frac d2 = r-\frac \delays2 = \ell+\frac12$ and for the Mat\'ern kernel the rate is $\mu$ since $s-\frac d2 = \mu$. Both bounds in \cref{thm:onestep} hold uniformly on the whole delay set. The bound \eqref{eq:onestep} is natural if the states of the data are prescribed, e.g., in simulations, whereas \eqref{eq:onestep_Z} only involves distances between delay vectors, at the price of the factor involving $c_\Phi$, which, together with the constant $C$, reflects the geometry of the delay set, cf.\ \cref{rem:filldist}. Moreover, $\tilde{\varphi}_h$ is defined on all of $\R^\delays$, which is essential for iterating the model in the subsequent subsection, since multi-step predictions may leave the delay set.

\subsection{Multi-step prediction}\label{sec:multistep}

Next, we provide error bounds for long-term predictions obtained from iterating the kernel model. Starting from a window of $\delays$ measured outputs, the predicted outputs along the approximated system are fed back into the delay vector. As a consequence, the predicted delay vectors may leave the delay set $\calZ_X$, so that \cref{thm:onestep}, which bounds the error on $\calZ_X$ only, cannot be applied along the predicted trajectory. To control the propagation of errors also outside of $\calZ_X$, we first show that the interpolant $\tilde{\eta}_h = S_Z\tilde{\eta}$ is Lipschitz continuous on all of $\R^\delays$, with a Lipschitz constant which does not depend on the data.

\begin{lemma}[Lipschitz bound independent of the data]\label{lem:lipschitz}
Let \cref{ass:delay,ass:kernel} hold with $r>\frac \delays2+1$. Then $k_0 \in C^2(\mathbb{R}^\delays)$ and
\begin{equation}
\label{eq:Lk}
L^2_k := \sup_{w\in\R^\delays}\|D^2k_0(w)\| = \|D^2k_0(0)\|<\infty ,
\end{equation}
where $\|D^2k_0(w)\|$ denotes the spectral norm of the Hessian. Moreover, for all pairwise distinct centers $z_1,\ldots,z_M\in \overline{\calZ_X}$ and all $g\in\calN_k(\calZ_X)$, the interpolant \eqref{eq:SZ} satisfies
\begin{equation}
\label{eq:lipschitz}
\big|(S_Zg)(z)-(S_Zg)(z')\big|\ \le\ L_k\,\|g\|_{\calN_k(\calZ_X)}\,\|z-z'\|,\qquad z,z'\in\R^\delays.
\end{equation}
\end{lemma}

\begin{proof}
By \cref{ass:kernel}, $0<\widehat{k_0}(\xi)\le c_2(1+\|\xi\|^2)^{-r}$, so that
\begin{equation*}
\int_{\R^\delays}(1+\|\xi\|^2)\,\widehat{k_0}(\xi)\,d\xi<\infty
\end{equation*}
since $2r-2>\delays$. The Fourier inversion formula \cite[Corollary~5.24]{Wend04} and differentiation under the integral by dominated convergence yield $k_0\in C^2(\R^\delays)$ and
\begin{equation*}
v^\top D^2k_0(w)v = -(2\pi)^{-\delays/2}\int_{\R^\delays}(v^\top\xi)^2\,\widehat{k_0}(\xi)\,e^{iw^\top\xi}\,d\xi \,,
\end{equation*}
for $w, v \in \R^\delays$. Since $\widehat{k_0}\ge0$, this implies that $|v^\top D^2k_0(w)v|\le-v^\top D^2k_0(0)v$. Taking the supremum over all unit vectors $v$ and using the symmetry of the Hessian gives \eqref{eq:Lk}. \par
For $f\in\calN_k(\R^\delays)$ and $z,z'\in\R^\delays$, the reproducing property and the Cauchy--Schwarz inequality yield $|f(z)-f(z')|\le\|f\|_{\calN_k(\R^\delays)}\,d_k(z,z')$, where 
\begin{equation*}
d^2_k(z,z') = \|k(z,\cdot)-k(z',\cdot)\|_{\calN_k(\R^\delays)}^2 = 2\big(k_0(0) - k_0(z-z')\big) \,.
\end{equation*}
Since $k$ is symmetric, $k_0$ is even, so that $\nabla k_0(0) = 0$, and Taylor's theorem with \eqref{eq:Lk} gives $d_k(z,z')\le L_k\|z-z'\|$. \par
Finally, let $G\in\calN_k(\R^\delays)$ with $G|_{\calZ_X} = g$ and $\|G\|_{\calN_k(\R^\delays)} = \|g\|_{\calN_k(\calZ_X)}$, cf.\ \eqref{eq:native_delayset}. By continuity, $G(z_\ell) = g(z_\ell)$ also for centers $z_\ell\in\partial\calZ_X$, so that $S_Zg$ is the interpolant of $G$. By the minimum-norm property of kernel interpolation \cite[Theorem~13.2]{Wend04} it follows that
\begin{equation*}
   \|S_Zg\|_{\calN_k(\R^\delays)}\le\|G\|_{\calN_k(\R^\delays)} = \|g\|_{\calN_k(\calZ_X)}\,. 
\end{equation*} 
Applying the Lipschitz bound to $f = S_Zg$ then yields the assertion \eqref{eq:lipschitz}.
\end{proof}

We note that the estimate $|f(z)-f(z')|\le\|f\|_{\calN_k(\R^\delays)}\,d_k(z,z')$ in the above proof is well-known, cf.\ \cite[Proposition~4.30]{SteiChri08} and \cite[Proposition~3.1]{Fied23}, and by \cite[Theorem~4.1]{ReveZhan26}, $L_k$ is the smallest constant with $d_k(z,z')\le L_k\|z-z'\|$ for all $z,z'\in\R^\delays$.

\begin{theorem}[Multi-step error]\label{thm:multistep}
Let \cref{ass:delay,ass:kernel} hold with $r>\frac \delays2+1$, and let $z_1,\ldots,z_M\in \overline{\calZ_X}$ be pairwise distinct. Let $x_0\in\Omega$, $x_k := \varphi^k(x_0)$ and $y_k := \eta(x_k)$ for $k\in\N_0$, let $K\ge \delays$, and assume that $x_k\in\Omega_X$ for $k = \delays-1,\ldots,K-1$. Let $\widehat y_k := y_k$ for $k = 0,\ldots,\delays-1$ and generate $\widehat y_k$ for $\tau \leq k \leq K$ by \eqref{eq:measurement_approx_recursion}.  Then, setting $a := \max\{1,\sqrt \delays\,L_k\|\tilde{\eta}\|_{\calN_k(\calZ_X)}\}$ with $L_k$ from \eqref{eq:Lk},
\begin{equation}\label{eq:multistep}
\max_{0\le k\le K}|y_k-\widehat y_k|\ \le\ \sup_{z\in\calZ_X}|\tilde{\eta}(z)-\tilde{\eta}_h(z)|\,\sum_{i=0}^{K-\delays}a^i .
\end{equation}
Moreover, if $C,h_0$ denote the constants of \cref{prop:interp_delay}, then
\begin{align*}
\max_{0\le k\le K}|y_k-\widehat y_k| &\le C\,h_\calX^{\,s-\frac d2}\,\|\eta\circ\varphi\|_{H^s(\Omega_X)}\sum_{i=0}^{K-\delays}a^i &&\text{if } h_\calX\le h_0.
\end{align*}
\end{theorem}

\begin{proof}
By \cref{thm:onestep}, $\tilde{\eta}\in\calN_k(\calZ_X)$ and $\tilde{\eta}_h = S_Z\tilde{\eta}$. Let $E_k := \max_{0\le j\le k}|y_j-\widehat y_j|$, so that $E_{\delays-1} = 0$, and let $\delays-1\le k\le K-1$. Since $\varphi^{-j}(x_k) = x_{k-j}$ for $0\le j\le k$, the delay vector $z_k = \Phi(x_k) = (y_k,\ldots,y_{k-\delays+1})$ lies in $\calZ_X$, and $y_{k+1} = \tilde{\eta}(z_k)$ by \eqref{eq:gamma_psi}. Moreover, $\widehat y_{k+1} = \tilde\eta_h(\widehat z_k)$ with $\widehat z_k = (\widehat y_k,\ldots,\widehat y_{k-\delays+1})$, and each entry of $z_k-\widehat z_k$ is bounded by $E_k$, i.e., $\|z_k-\widehat z_k\|\le\sqrt \delays\,E_k$. Hence, \cref{lem:lipschitz} with $g = \tilde\eta$ yields
\begin{align*}
|y_{k+1}-\widehat y_{k+1}| &\le|\tilde\eta(z_k)-\tilde\eta_h(z_k)|+|\tilde\eta_h(z_k)-\tilde\eta_h(\widehat z_k)|\le\sup_{z\in\calZ_X}|\tilde\eta(z)-\tilde\eta_h(z)|+aE_k .
\end{align*}
Since $a\ge1$, the right-hand side also bounds $E_k$, so that $E_{k+1}$ obeys the same bound, and induction over $k$ yields \eqref{eq:multistep}. Bounding the supremum by \eqref{eq:onestep} yields the claim.
\end{proof}

Since $a$ does not depend on the data, the multi-step error inherits the rate of \cref{thm:onestep} for every fixed horizon, whereas the bound may grow exponentially in $K$ if $a>1$. The condition $r>\frac \delays2+1$ holds for the Wendland kernels with $\ell\ge1$ and the Mat\'ern kernels with $\mu>1$.

\subsection{Reconstruction of the state}\label{sec:state_learning}

The previous results apply to output predictions from output histories alone. We now consider the additional task of reconstructing the original state from measured outputs. To this end, assume that, in addition to \eqref{eq:data}, the states $x_\ell$ are given, and let
\begin{equation*}
\widehat X(z) := [x_1,\ldots,x_M]\,\bbK_Z^{-1}\big(k(z_\ell,z)\big)_{\ell=1}^M
\end{equation*}
for $z\in\R^\delays$. In other words, $\widehat X = S_Z\Phi^{-1}$ componentwise.

\begin{theorem}[State reconstruction]\label{thm:state}
Let \cref{ass:delay,ass:kernel} hold and let $C,h_0$ be the constants of \cref{prop:interp_delay}. Then, for all pairwise distinct centers $z_1,\ldots,z_M\in \overline{\calZ_X}$,
\begin{align}
\sup_{z\in\calZ_X}\big\|\Phi^{-1}(z)-\widehat X(z)\big\| &\le C\,h_\calX^{\,s-\frac d2}\|\pi\|_{H^s(\Omega_X)} &&\text{if } h_\calX\le h_0,
\end{align}
where $\pi(x) := x$ denotes the identity on $\Omega_X$ and $\|\pi\|_{H^s(\Omega_X)}^2 := \sum_{i=1}^d\|\pi_i\|_{H^s(\Omega_X)}^2$.
\end{theorem}

\begin{proof}
The components of $\Phi^{-1}$ satisfy $(\Phi^{-1})_i\circ\Phi = \pi_i$ on $\Omega_X$, where $\pi_i(x) = x_i$ belongs to $H^s(\Omega_X)$. By \cref{lem:conjugacy}(i), $(\Phi^{-1})_i$ belongs to $\calN_k(\calZ_X)$, and its values at the centers are the components of $x_\ell$, so that the components of $\widehat X$ are its interpolants. \cref{prop:interp_delay}, applied componentwise, and summation yield the assertion.
\end{proof}

Combining the reconstruction with the multi-step prediction of the outputs yields a prediction of the states from a window of measured outputs. To this end, let the hypotheses of \cref{thm:multistep,thm:state} hold, assume in addition that $x_K\in\Omega_X$, and let $\widehat x_k := \widehat X(\widehat z_k)$ with $\widehat z_k := (\widehat y_k,\ldots,\widehat y_{k-\delays+1})$ for $k = \delays-1,\ldots,K$. By \cref{lem:lipschitz}, applied to each component of $\widehat X = S_Z\Phi^{-1}$, the map $\widehat X$ is Lipschitz continuous on $\R^\delays$ with the constant $\Lambda_X := L_k\big(\sum_{i=1}^d\|(\Phi^{-1})_i\|_{\calN_k(\calZ_X)}^2\big)^{1/2}$. Since $x_k = \Phi^{-1}(z_k)$ with $z_k := \Phi(x_k)\in\calZ_X$ and since each entry of $z_k-\widehat z_k$ is bounded by the left-hand side of \eqref{eq:multistep}, we obtain for k = $\delays-1,\ldots,K,$
\begin{equation*}
\begin{aligned}
\|x_k-\widehat x_k\|\ &\leq \sup_{z\in\calZ_X}\big\|\Phi^{-1}(z)-\widehat X(z)\big\| +\sqrt \delays\,\Lambda_X\sup_{z\in\calZ_X}|\tilde\eta(z)-\tilde\eta_h(z)|\sum_{i=0}^{K-\delays}a^i
\end{aligned}
\end{equation*}
where $a$ is as in \cref{thm:multistep}. By \cref{thm:onestep,thm:state}, both suprema are bounded in terms of $h_\calX$ as well as in terms of $h_Z$.

\section{Numerical experiments}\label{sec:numerics}

We illustrate our results with the H\'enon map in \cref{subsec:henon}, the Duffing oscillator with only the position measured in \cref{subsec:ex_system}, and the three-dimensional Lorenz system in \cref{subsec:lorenz}. To illustrate the main results, we have deliberately chosen basic examples and simple implementation of kernel interpolation, with uniform grids, compactly supported kernels and a direct solution of the interpolation system without regularization. These examples support the one-step error rates of \cref{thm:onestep}, the multi-step bounds of \cref{thm:multistep} and the reconstruction of the state by \cref{thm:state}. In all examples, we use the Wendland kernels $\phi_{\delays,\ell}$, $\ell = 1,2,3$, cf.\ \cite[Section~9.4]{Wend04}, for which the guaranteed rate in \cref{thm:onestep} is $\ell+\frac12$ for every $\delays$ by \cref{cor:kernels}(a). The states of the data lie on uniform grids of width $\delta$ on $\overline{\Omega_X}$, so that $h_\calX = \delta/\sqrt2$ for $d = 2$ and $h_\calX = \sqrt3\,\delta/2$ for $d = 3$, and the uniform one-step error $\sup_{\calZ_X}|\tilde\eta-\tilde\eta_h|$ is evaluated at the images of the cell centers. Since $\calZ_X = \Phi(\Omega_X)$, we estimate $h_Z$ in \eqref{eq:fill} by $\max_{x\in F}\min_{\ell}\|\Phi(x)-z_\ell\|$, where $F$ is the grid refined by the factor $8$.

\subsection{The H\'enon map}\label{subsec:henon}

\begin{figure}[ht!]
\centering
\includegraphics[width=.9\textwidth]{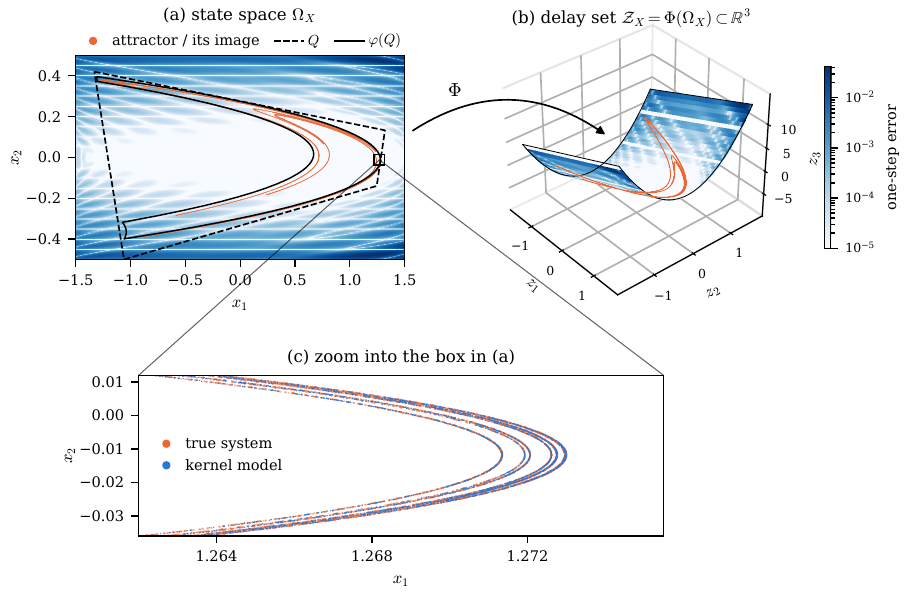}
\caption{H\'enon map. (a) Pointwise one-step error $|\tilde\eta(\Phi(x))-\tilde\eta_h(\Phi(x))|$ on $\Omega_X$ for $\ell = 2$ and $\delta = 0.05$, together with the quadrilateral $Q$ of \cref{prop:henon}, its image $\varphi(Q)$ and the attractor. (b) The same error on the delay set $\calZ_X = \Phi(\Omega_X)\subset\R^3$, with the image of the attractor. (c) Zoom into the small box marked in (a), with the orbit of the kernel model for $\ell = 2$ and $\delta = 0.025$.}\label{fig:henon_attr}
\end{figure}

We consider the H\'enon map \cite{Hen76}
\begin{equation}\label{eq:henon}
x^+ = \varphi(x) := \big(1-ax_1^2+x_2,\ bx_1\big),\qquad \eta(x) := x_1,\qquad a = 1.4,\quad b = 0.3,
\end{equation}
which possesses a chaotic attractor. The domains are $\Omega = \R^2$, $\Omega_X = (-1.5,1.5)\times(-0.5,0.5)$ and $\Omega_Y = (-3,2)\times(-1,1)$. With the inverse $\varphi^{-1}(x) = \big(x_2/b,\ x_1-1+ax_2^2/b^2\big)$ and $\delays= 3$ delays, we obtain
\begin{equation}\label{eq:henon_Phi}
\Phi(x) = \Big(x_1,\ \frac{x_2}{b},\ \frac1b\Big(x_1-1+\frac{a}{b^2}\,x_2^2\Big)\Big),\qquad  \tilde\varphi(z) = \big(1-az_1^2+bz_2,\ z_1,\ z_2\big) ,
\end{equation}
i.e., the delay set is a piece of the graph of $(z_1,z_2)\mapsto(z_1-1+az_2^2)/b$, cf.\ \cref{fig:henon_attr}(b), and $\tilde\varphi$ provides the dynamics \eqref{eq:delay_system} in delay coordinates, i.e., $y_{k+1} = \tilde\eta(y_k,y_{k-1},y_{k-2}) = 1-ay_k^2+by_{k-1}$. \Cref{ass:delay} holds with $d = 2$, $\delays = 3$, any $m\in\N$ and $V = \R^2$, see \cref{prop:henon} in \cref{app:verification}.

\smallskip\noindent\textbf{One-step prediction.} We use grids of width $\delta\in\{0.2,0.1,0.05,0.025\}$, i.e., $M\in\{96,\ldots,4961\}$. Since the delay map strongly stretches the state space, $h_Z$ is much larger than $h_\calX$, so that we use the large support radius $\rho = 20$. On the finest grids, the observed orders with respect to both $h_\calX$ and $h_Z$ reach the rates $\ell+\frac12$, cf.\ \cref{tab:henon_conv}. 

\begin{table}[ht!]
\caption{H\'enon map. Uniform one-step error for the kernels $\phi_{3,\ell}$ with $\rho = 20$ on grids of width $\delta$, and observed orders with respect to $h_\calX$ and, in parentheses, $h_Z$. The predicted rate is at least $\ell+\frac12$.}\label{tab:henon_conv}
\centering\footnotesize\setlength{\tabcolsep}{3.5pt}
\begin{tabular}{ccc|cc|cc|cc}
 & & & \multicolumn{2}{c|}{$\ell = 1$} & \multicolumn{2}{c|}{$\ell = 2$} & \multicolumn{2}{c}{$\ell = 3$}\\
$\delta$ & $h_\calX$ & $h_Z$ & error & order & error & order & error & order\\
\hline
$0.2$ & $0.1414$ & $1.780$ & $1.63$ & -- & $9.57\cdot10^{-1}$ & -- & $7.45\cdot10^{-1}$ & --\\
$0.1$ & $0.0707$ & $1.064$ & $3.99\cdot10^{-1}$ & $2.03$ ($2.73$) & $2.45\cdot10^{-1}$ & $1.97$ ($2.65$) & $1.85\cdot10^{-1}$ & $2.01$ ($2.71$)\\
$0.05$ & $0.0354$ & $0.557$ & $1.37\cdot10^{-1}$ & $1.55$ ($1.66$) & $4.15\cdot10^{-2}$ & $2.56$ ($2.74$) & $2.24\cdot10^{-2}$ & $3.05$ ($3.26$)\\
$0.025$ & $0.0177$ & $0.284$ & $4.06\cdot10^{-2}$ & $1.75$ ($1.81$) & $5.99\cdot10^{-3}$ & $2.79$ ($2.88$) & $1.97\cdot10^{-3}$ & $3.50$ ($3.61$)\\
\end{tabular}
\end{table}

The pointwise error is largest for large $|x_2|$, i.e., on the steep parts of the delay set, where the delay map stretches most, cf.\ \cref{fig:henon_attr}(a) and~(b). On the region $|x_2|<0.4$, which contains the attractor, it is about one order of magnitude smaller. Although our bounds are formulated in the supremum norm, the analysis localizes: on a Lipschitz subdomain $U\subset\Omega_X$, the proof of \cref{prop:interp_delay} applies with the fill distance of the centers in $\overline U$, the bi-Lipschitz constants of $\Phi$ on $U$ and constants $C,h_0$ depending on $U$, while the norm of the target function remains the one on $\Omega_X$. On our uniform grids, however, the local and the global fill distance coincide, so that the localized bounds do not resolve the observed difference.

\smallskip\noindent\textbf{Long-term behavior.} Due to the chaotic dynamics, individual predictions eventually deviate from the true trajectory, but the kernel model reproduces the attractor: for $\ell = 2$ and $\delta = 0.025$, every point of a long orbit of the kernel model has a nearby point on a long orbit of the true system, and vice versa. Mapped to the state space by $(y_k,y_{k-1}) = (x_1,x_2/b)$, the orbit of the kernel model even resolves the layered structure of the attractor, cf.\ \cref{fig:henon_attr}(c).

\subsection{The Duffing oscillator}\label{subsec:ex_system}
We consider the double-well oscillator
\begin{equation}\label{eq:duffing}
\dot x = f(x) := \big(x_2,\ x_1-3x_1^3\big),\qquad \eta(x) := x_1,
\end{equation}
with the conserved energy $H(x) = \frac12x_2^2-\frac12x_1^2+\frac34x_1^4$, i.e., the benchmark of \cite[Section~6.1]{KoehPhil25}, but only the position is measured, and the velocity has to be recovered from consecutive positions. We take the time-$\dt$ flow map $\varphi := \varphi_{\dt}$ with $\dt = 0.25$, $\delays= 3$ delays, $\Omega = \R^2$, $\Omega_X = (-2,2)^2$ and $\Omega_Y = (-3,3)\times(-5,5)$. \Cref{ass:delay} holds with $d = 2$ and any $m\in\N$, see \cref{prop:ex_assumption}, whose hypotheses we check numerically. The delay map compresses the velocity direction by a factor of about $\dt$, cf.\ \cref{rem:filldist} and Step~3 of the proof of \cref{prop:ex_assumption}.

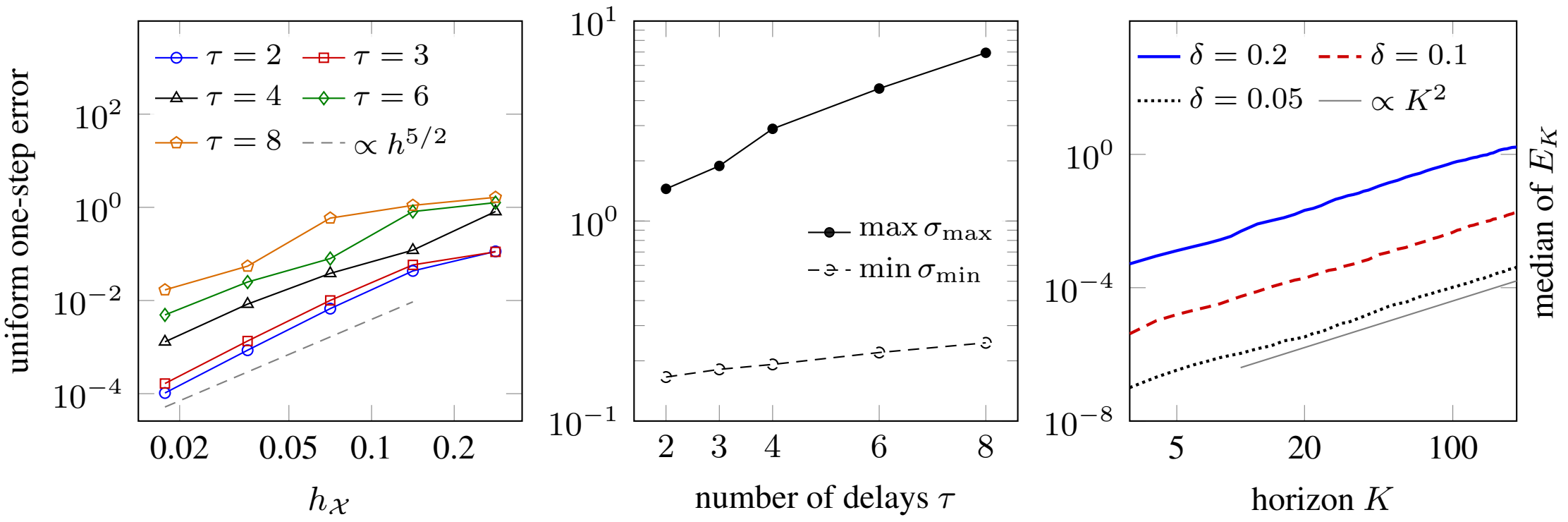
\begin{figure}[ht!]
\centering
\begin{tikzpicture}
\begin{loglogaxis}[
    name=left,
    ylabel={uniform one-step error},
    ylabel style={yshift=-3pt},
    legend style={
        at={(0.03,0.97)}, anchor=north west,
        legend columns=2, fill=white, fill opacity=0.85,
        text opacity=1, draw=none, font=\scriptsize,
        inner sep=1pt,
        /tikz/every even column/.append style={column sep=0.3em}
    },
    legend cell align=left, shortlegend,
    xlabel={$h_\calX$},
    scale only axis,
    width=0.24\textwidth, height=0.25\textwidth,
    xmin=1.4142e-02, xmax=3.5355e-01,
    ymin=2.5845e-05, ymax=1e4,
    ytick={1e-4,1e-2,1,1e2},
    xtick={0.02,0.05,0.1,0.2},
    xticklabels={0.02,0.05,0.1,0.2},
    tick label style={font=\footnotesize},
    label style={font=\footnotesize}
]
\addplot[blue, mark=o, mark size=1.4pt] coordinates {(2.8284e-01,1.1326e-01) (1.4142e-01,4.3157e-02) (7.0711e-02,6.6879e-03) (3.5355e-02,8.5654e-04) (1.7678e-02,1.0338e-04)};
\addplot[red!80!black, mark=square, mark size=1.2pt] coordinates {(2.8284e-01,1.1085e-01) (1.4142e-01,5.8176e-02) (7.0711e-02,1.0046e-02) (3.5355e-02,1.3499e-03) (1.7678e-02,1.6514e-04)};
\addplot[black, mark=triangle, mark size=1.7pt] coordinates {(2.8284e-01,8.1444e-01) (1.4142e-01,1.2034e-01) (7.0711e-02,3.8226e-02) (3.5355e-02,8.3701e-03) (1.7678e-02,1.2972e-03)};
\addplot[green!50!black, mark=diamond, mark size=1.7pt] coordinates {(2.8284e-01,1.2632e+00) (1.4142e-01,8.1215e-01) (7.0711e-02,7.9540e-02) (3.5355e-02,2.4925e-02) (1.7678e-02,4.9030e-03)};
\addplot[orange!85!black, mark=pentagon, mark size=1.6pt] coordinates {(2.8284e-01,1.6402e+00) (1.4142e-01,1.1024e+00) (7.0711e-02,5.8745e-01) (3.5355e-02,5.4557e-02) (1.7678e-02,1.6913e-02)};
\addplot[gray, densely dashed] coordinates {(1.7678e-02,5.1690e-05) (1.4142e-01,9.3569e-03)};
\legend{$\delays = 2$, $\delays = 3$, $\delays = 4$, $\delays = 6$, $\delays = 8$, $\propto h^{5/2}$}
\end{loglogaxis}

\begin{semilogyaxis}[
    name=middle,
    at={(left.south east)}, anchor=south west,
    xshift=0.07\textwidth,
    scale only axis,
    width=0.24\textwidth, height=0.25\textwidth,
    xlabel={number of delays $\delays$},
    xmin=1.4, xmax=8.6,
    xtick={2,3,4,6,8},
    ymin=0.1, ymax=10,
    legend style={
        at={(0.97,0.42)}, anchor=east,
        legend columns=1, fill=white, fill opacity=0.85,
        text opacity=1, draw=none, font=\scriptsize,
        inner sep=1pt
    },
    legend cell align=left, shortlegend,
    tick label style={font=\footnotesize},
    label style={font=\footnotesize}
]
\addplot[black, mark=*, mark size=1.2pt] coordinates {(2.0000e+00,1.4482e+00) (3.0000e+00,1.8864e+00) (4.0000e+00,2.8913e+00) (6.0000e+00,4.5975e+00) (8.0000e+00,6.9383e+00)};
\addplot[black, densely dashed, mark=o, mark size=1.4pt] coordinates {(2.0000e+00,1.6591e-01) (3.0000e+00,1.8127e-01) (4.0000e+00,1.9191e-01) (6.0000e+00,2.2008e-01) (8.0000e+00,2.4607e-01)};
\legend{$\max\sigma_{\max}$, $\min\sigma_{\min}$}
\end{semilogyaxis}

\begin{loglogaxis}[
    at={(middle.south east)}, anchor=south west,
    xshift=0.07\textwidth,
    scale only axis,
    width=0.242\textwidth, height=0.25\textwidth,
    xmin=3, xmax=200,
    xtick={5,20,100},
    xticklabels={5,20,100},
    ymin=1e-8, ymax=1e4,
    ytick={1e-8,1e-4,1},
    xlabel={horizon $K$},
    ylabel={median of $E_K$},
    ylabel style={
        at={(axis description cs:0.9,0.5)},
        anchor=north,
        yshift=-10pt
    },
    legend style={
        at={(0.01,0.97)}, anchor=north west,
        legend columns=2, fill=white, fill opacity=0.85,
        text opacity=1, draw=none, font=\scriptsize,
        inner sep=.5pt,
        /tikz/every even column/.append style={column sep=0.15em}
    },
    legend cell align=left, shortlegend,
    tick label style={font=\footnotesize},
    label style={font=\footnotesize}
]
\addplot[thick, blue] coordinates {(3,5.1882e-04) (4,8.9134e-04) (5,1.2899e-03) (6,1.7159e-03) (7,2.1706e-03) (8,2.7388e-03) (9,3.4764e-03) (10,4.9084e-03) (12,8.1663e-03) (14,1.0339e-02) (16,1.2598e-02) (18,1.5876e-02) (20,2.0906e-02) (22,2.3991e-02) (24,2.9149e-02) (26,3.6883e-02) (28,4.4803e-02) (30,5.0446e-02) (32,5.7669e-02) (34,6.2245e-02) (36,6.8576e-02) (38,7.8459e-02) (40,8.4539e-02) (45,1.1308e-01) (50,1.4111e-01) (55,1.6674e-01) (60,2.0625e-01) (65,2.4084e-01) (70,2.7130e-01) (75,3.2000e-01) (80,3.6558e-01) (85,4.0721e-01) (90,4.5279e-01) (95,5.0248e-01) (100,5.6224e-01) (105,6.1232e-01) (110,6.4848e-01) (115,6.8545e-01) (120,7.4696e-01) (125,7.9703e-01) (130,8.2935e-01) (135,8.9443e-01) (140,9.4089e-01) (145,9.7054e-01) (150,1.0603e+00) (155,1.1083e+00) (160,1.2070e+00) (165,1.3211e+00) (170,1.3911e+00) (175,1.4440e+00) (180,1.4680e+00) (185,1.5415e+00) (190,1.6112e+00) (195,1.6357e+00) (200,1.6546e+00)};
\addplot[thick, red!80!black, densely dashed] coordinates {(3,4.1418e-06) (4,1.0192e-05) (5,1.5634e-05) (6,2.1052e-05) (7,2.6474e-05) (8,3.3009e-05) (9,4.3031e-05) (10,5.4521e-05) (12,7.7112e-05) (14,1.0711e-04) (16,1.3646e-04) (18,1.6918e-04) (20,1.9147e-04) (22,2.3532e-04) (24,2.7662e-04) (26,3.3152e-04) (28,3.5780e-04) (30,4.2122e-04) (32,4.6725e-04) (34,5.1266e-04) (36,5.6960e-04) (38,6.3876e-04) (40,6.9936e-04) (45,9.9241e-04) (50,1.1638e-03) (55,1.4335e-03) (60,1.6084e-03) (65,1.9272e-03) (70,2.2099e-03) (75,2.5111e-03) (80,2.9419e-03) (85,3.2409e-03) (90,3.6679e-03) (95,4.0605e-03) (100,4.5844e-03) (105,5.2919e-03) (110,5.6845e-03) (115,5.9784e-03) (120,7.1219e-03) (125,7.4973e-03) (130,8.1233e-03) (135,8.4554e-03) (140,9.3278e-03) (145,9.8518e-03) (150,1.0272e-02) (155,1.1382e-02) (160,1.1714e-02) (165,1.2078e-02) (170,1.3175e-02) (175,1.3778e-02) (180,1.4920e-02) (185,1.5772e-02) (190,1.6464e-02) (195,1.7558e-02) (200,1.8179e-02)};
\addplot[thick, black, densely dotted] coordinates {(3,1.0055e-07) (4,2.0672e-07) (5,3.3511e-07) (6,4.8433e-07) (7,6.2698e-07) (8,7.9959e-07) (9,9.3943e-07) (10,1.0719e-06) (12,1.4788e-06) (14,1.8293e-06) (16,2.5457e-06) (18,2.8895e-06) (20,3.3327e-06) (22,4.2608e-06) (24,4.7436e-06) (26,5.8778e-06) (28,7.1289e-06) (30,8.6290e-06) (32,9.0260e-06) (34,1.0546e-05) (36,1.2110e-05) (38,1.3796e-05) (40,1.5766e-05) (45,2.1215e-05) (50,2.7717e-05) (55,3.3124e-05) (60,3.6325e-05) (65,4.5049e-05) (70,5.3681e-05) (75,6.0428e-05) (80,6.7875e-05) (85,7.6746e-05) (90,8.4750e-05) (95,9.2771e-05) (100,1.0349e-04) (105,1.1018e-04) (110,1.2614e-04) (115,1.3175e-04) (120,1.4242e-04) (125,1.5744e-04) (130,1.7343e-04) (135,1.8204e-04) (140,1.9161e-04) (145,2.1496e-04) (150,2.2432e-04) (155,2.4961e-04) (160,2.6515e-04) (165,2.7841e-04) (170,2.9479e-04) (175,3.0813e-04) (180,3.5122e-04) (185,3.5706e-04) (190,3.7052e-04) (195,3.7520e-04) (200,4.2027e-04)};
\addplot[gray, domain=10:200, samples=2] {4e-9*x^2};
\legend{$\delta = 0.2$, $\delta = 0.1$, $\delta = 0.05$, $\propto K^2$}
\end{loglogaxis}
\end{tikzpicture}
\caption{Duffing oscillator. Left: uniform one-step error for $\ell = 2$ and $\delays$ delays, with a line of slope $\frac52$, i.e., of the guaranteed rate. Middle: extreme singular values of $D\Phi$ on $\overline{\Omega_X}$ against $\delays$. Right: median of the multi-step error over $200$ initial states in $\{H\le1\}$ for $\ell = 2$ and $\delays = 3$.}
\label{fig:duffing_delays}
\end{figure}

\smallskip\noindent\textbf{Number of delays.} We use the support radius one, grids of width $\delta\in\{0.4,0.2,0.1,0.05, 0.025\}$, and the classical fourth-order Runge--Kutta method with forty substeps per $\dt$ to compute the windows. In this experiment, $h_Z$ and $h_\calX$ nearly coincide and observed error rates are both at least $\ell+\frac12$ in \cref{fig:duffing_delays}. Since the rate $\ell+\frac12$ does not depend on $\delays$, we measure the one-step error for $\delays\in\{2,3,4,6,8\}$, adding the grid of width $\delta = 0.025$. \Cref{ass:delay} holds for $\delays\ge3$ by \cref{prop:ex_assumption}(ii). As $\delays$ grows, the largest singular value of $D\Phi$, i.e., $L_\Phi$, grows strongly, whereas the smallest one only grows slightly, cf.\ \cref{fig:duffing_delays}. The delay set is thus stretched, so that $h_Z$ and the error increase with $\delays$ on the same grids. On the finest grids, the observed orders are close to or above $\frac52$ for $\delays\le6$, whereas the grids are still too coarse for $\delays = 8$. Hence, additional delays do not change the rate, but they increase $h_Z$ for a given number of centers, so that for exact data, the smallest number of delays for which $\Phi$ is an embedding is preferable.

\smallskip\noindent\textbf{Pointwise error and state prediction.} The pointwise one-step error is concentrated close to $\partial\Omega_X$ and much smaller in the interior. For $\ell = 2$, $\delta = 0.05$ and three initial states in $\{H\le1\}$, the states $\widehat x_k = \widehat X(\widehat z_k)$ of \cref{sec:state_learning}, predicted from the first three measured positions, deviate from the true states by less than the uniform one-step error over $80$ steps, i.e., $20$ time units, although the velocity is never measured.

\smallskip\noindent\textbf{Multi-step prediction.} Since $\{H\le1\}\subset\Omega_X$ is invariant, \cref{thm:multistep} applies for every horizon to initial states in $\{H\le1\}$. For $200$ such states and $\ell = 2$, the median of $E_K$ decreases under refinement for every fixed $K$ and grows only like $K^2$, cf.\ the right panel of \cref{fig:duffing_delays}, which is typical for integrable systems under non-conservative perturbations \cite[Section~X.3]{HairLubiWann06}. For such stable systems, a backward error analysis, cf.\ \cite[Chapter~IX]{HairLubiWann06}, may be used to show that the error does not grow exponentially. In contrast, the amplification factor of \cref{thm:multistep} is a worst case over all of $\R^\delays$, so that \eqref{eq:multistep} is very pessimistic beyond a few steps.

\subsection{The Lorenz system}\label{subsec:lorenz}

As a three-dimensional example, we consider the Lorenz system \cite{Lore63}
\begin{equation}\label{eq:lorenz}
\dot x = f(x) := \big(\sigma(x_2-x_1),\ x_1(r-x_3)-x_2,\ x_1x_2-\beta x_3\big),\qquad \eta(x) := x_1,
\end{equation}
with $\sigma = 10$, $r = 28$ and $\beta = \frac83$. We take the time-$\dt$ flow map $\varphi := \varphi_{\dt}$ with $\dt = 0.1$, $\Omega = \R^3$, $\delays= 4$ delays and the boxes $\Omega_X = (4,12)\times(4,12)\times(21,33)$ and $\Omega_Y = (3,14)\times(0.5,16)\times(17,36)$ around the equilibrium $(6\sqrt2,6\sqrt2,27)$. The whole attractor is excluded, since $\Phi$ maps the invariant $x_3$-axis to zero, so that (A3) fails on every domain which meets it. (A1) holds with $d = 3$ and any $m\in\N$, and we check (A2) and (A3) numerically, see \cref{app:verification}.

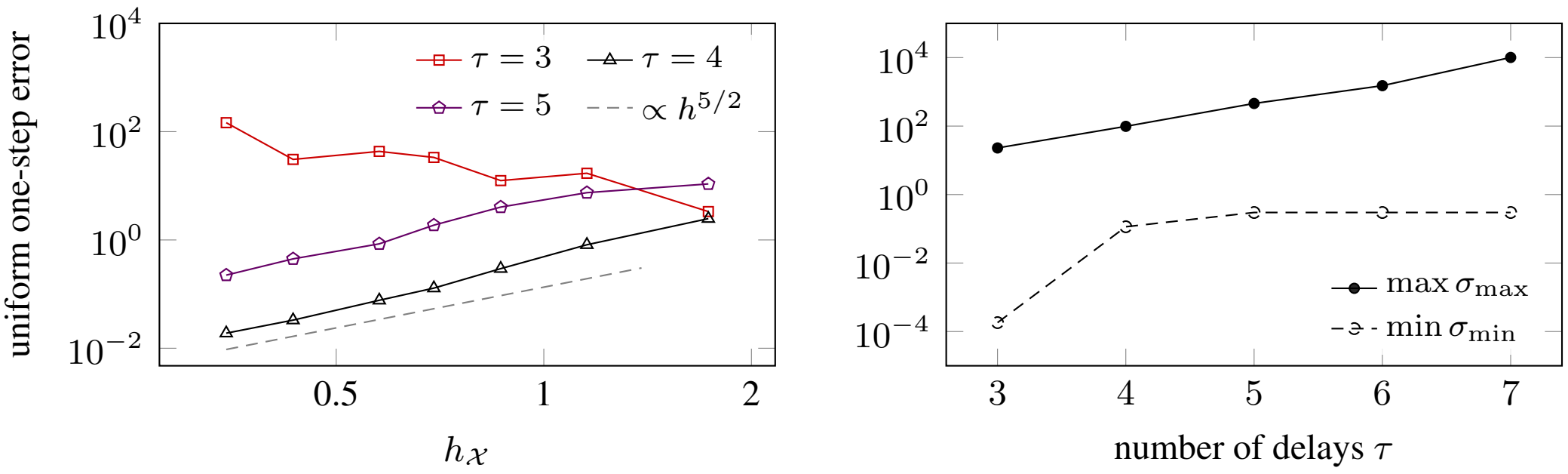
\begin{figure}[ht!]
\centering
\begin{tikzpicture}
\begin{loglogaxis}[name=left, ylabel={uniform one-step error}, xlabel={$h_\calX$}, scale only axis, width=0.36\textwidth, height=0.2\textwidth, xmin=2.7713e-01, xmax=2.1651e+00, ymin=4.7435e-03, ymax=1e4, ytick={1e-2,1,1e2,1e4}, xtick={0.5,1,2}, xticklabels={0.5,1,2}, legend style={at={(0.97,0.97)}, anchor=north east, legend columns=2, fill=white, fill opacity=0.85, text opacity=1, draw=none, font=\scriptsize, inner sep=1pt, /tikz/every even column/.append style={column sep=0.6em}}, legend cell align=left, shortlegend, tick label style={font=\footnotesize}, label style={font=\footnotesize}]
\addplot[red!80!black, mark=square, mark size=1.2pt] coordinates {(1.7321e+00,3.3447e+00) (1.1547e+00,1.7049e+01) (8.6603e-01,1.2479e+01) (6.9282e-01,3.3440e+01) (5.7735e-01,4.3226e+01) (4.3301e-01,3.0726e+01) (3.4641e-01,1.4648e+02)};
\addplot[black, mark=triangle, mark size=1.7pt] coordinates {(1.7321e+00,2.4758e+00) (1.1547e+00,8.1490e-01) (8.6603e-01,2.9511e-01) (6.9282e-01,1.2890e-01) (5.7735e-01,7.6877e-02) (4.3301e-01,3.3061e-02) (3.4641e-01,1.8974e-02)};
\addplot[violet!80!black, mark=pentagon, mark size=1.6pt] coordinates {(1.7321e+00,1.0832e+01) (1.1547e+00,7.4689e+00) (8.6603e-01,4.0455e+00) (6.9282e-01,1.8759e+00) (5.7735e-01,8.4700e-01) (4.3301e-01,4.4713e-01) (3.4641e-01,2.2394e-01)};
\addplot[gray, densely dashed] coordinates {(3.4641e-01,9.4870e-03) (1.3856e+00,3.0358e-01)};
\legend{$\delays = 3$, $\delays = 4$, $\delays = 5$, $\propto h^{5/2}$}
\end{loglogaxis}
\begin{semilogyaxis}[at={(left.south east)}, anchor=south west, xshift=0.1\textwidth, xlabel={number of delays $\delays$}, scale only axis, width=0.36\textwidth, height=0.2\textwidth, xmin=2.6, xmax=7.4, xtick={3,4,5,6,7}, ymin=1e-5, ymax=1e5, ytick={1e-4,1e-2,1,1e2,1e4}, legend style={at={(0.97,0.03)}, anchor=south east, legend columns=1, fill=white, fill opacity=0.85, text opacity=1, draw=none, font=\scriptsize, inner sep=1pt}, legend cell align=left, shortlegend, tick label style={font=\footnotesize}, label style={font=\footnotesize}]
\addplot[black, mark=*, mark size=1.2pt] coordinates {(3.0000e+00,2.3001e+01) (4.0000e+00,9.8322e+01) (5.0000e+00,4.5840e+02) (6.0000e+00,1.5162e+03) (7.0000e+00,1.0109e+04)};
\addplot[black, densely dashed, mark=o, mark size=1.4pt] coordinates {(3.0000e+00,1.8199e-04) (4.0000e+00,1.1486e-01) (5.0000e+00,2.9975e-01) (6.0000e+00,2.9975e-01) (7.0000e+00,2.9976e-01)};
\legend{$\max\sigma_{\max}$, $\min\sigma_{\min}$}
\end{semilogyaxis}
\end{tikzpicture}
\caption{Lorenz system. Left: uniform one-step error for $\ell = 2$ and $\delays$ delays against $h_\calX$, with a line of slope $\frac52$, i.e., of the guaranteed rate. Right: extreme singular values of $D\Phi$ on $\overline{\Omega_X}$ against $\delays$.}\label{fig:lorenz_conv}
\end{figure}

\smallskip\noindent\textbf{One-step prediction.} We use the support radius $\rho = 30$, grids of width $\delta\in\{2,\frac43,1,0.8,\frac23,0.5,0.4\}$ giving $M\in\{175,\ldots,13671\}$, and the classical fourth-order Runge--Kutta method with $20$ substeps per $\dt$. On the finest grids, the observed orders are close to or above the predicted rate $\ell+\frac12$, and for $\ell = 2$, the errors are the curve for $\delays = 4$ in \cref{fig:lorenz_conv}. In terms of the number of centers, these rates correspond to $M^{-(\ell+1/2)/3}$, cf.\ the discussion after \cref{prop:interp_delay}, which explains the moderate accuracy compared to the two-dimensional examples. On the part of an orbit on the attractor which lies in $\Omega_X$, the one-step error is typically much smaller than its supremum.

\smallskip\noindent\textbf{Number of delays.} Here, the number of delays is limited from both sides, cf.\ \cref{fig:lorenz_conv}. For $\delays = 3$, $\det D\Phi$ changes sign in $\Omega_X$, so that $\Phi$ is not an immersion, and the error for $\ell = 2$ does not decrease under refinement. For $\delays\ge4$, the smallest singular value of $D\Phi$ on $\overline{\Omega_X}$ stays bounded away from zero, but the largest one grows exponentially in $\delays$. This reflects the strong volume contraction of the Lorenz flow: since $\operatorname{div}f = -(\sigma+1+\beta)$, the backward flow expands volumes by the factor $e^{(\sigma+1+\beta)\dt}$ per step. For $\delays = 5$, the error still converges but is about one order of magnitude larger than for $\delays = 4$. This is an observation of the trade-off described in \cref{rem:filldist} between redundancy for short and irrelevance for long windows of delays.

\section{Conclusions}\label{sec:conclusion}

We have analyzed kernel interpolation of the dynamics in delay coordinates from scalar output data. The native space of the delay kernel is the Sobolev space $H^s$ on the state domain, and the one-step error of the kernel model decays uniformly with the rate $h^{s-d/2}$ in the fill distance, measured either in the state space or relative to the delay set. Since the pullback kernel only involves the delay set, the fill distance decays like $M^{-1/d}$ for quasi-uniform data, so that the bounds do not suffer from the dimension $\delays$ of the delay space. Iterated predictions are controlled by a Lipschitz bound which does not depend on the data, and if the states belonging to the data are available, the same estimates cover the reconstruction and the prediction of the state. Future work includes the extension to Koopman-based prediction in delay coordinates, e.g., Hankel dynamic mode decomposition \cite{ArbaMezi17} or extended dynamic mode decomposition from partial observations \cite{PeitHard25}, for which the pullback kernel could provide error bounds with rates in the fill distance of the delay vectors.

\section*{Declarations}
The authors used a large language model (Claude Opus 5.5) to check for typographical and mathematical errors in the manuscript and to assist in the implementation of the numerical examples. The authors have composed the manuscript themselves and assume responsibility for all content.
        
\bibliographystyle{plain}
\bibliography{references}

\appendix
\crefalias{section}{appendix}
\section{\texorpdfstring{Verification of the assumptions for the examples}{Verification of the assumptions for the examples}}\label{app:verification}

\begin{proposition}[Verification of \cref{ass:delay} for the H\'enon map]\label{prop:henon}
\leavevmode
\begin{enumerate}[(i)]
\item \cref{ass:delay} holds with $d = 2$, $\delays= 3$, any $m\in\N$ and $V = \R^2$. Moreover, the constants of \cref{lem:filldistances} satisfy $c_\Phi\ge1$ and $L_\Phi\le52.1$.
\item Let $Q$ be the closed quadrilateral with the vertices $P_1 = (-1.33,0.42)$, $P_2 = (1.32,0.133)$, $P_3 =(1.245,-0.14)$ and $P_4 = (-1.06,-0.5)$ of \cite[Section~5, eq.~(14)]{Hen76}. Then $Q\subset\overline{\Omega_X}$ and $\varphi(Q) \subset \operatorname{int}Q$. In particular, $\operatorname{int}Q\subset\Omega_X$ is forward invariant.
\end{enumerate}
\end{proposition}

\begin{proof}
(i): Straightforward computations show that the polynomial map $\varphi^{-1}$ given in \cref{subsec:henon} is the inverse of $\varphi$, so $\varphi$ is a $C^\infty$-diffeomorphism of $\R^2$, and since $\eta$ is linear, (A1) holds for every $m\in\N$. For $x\in\overline{\Omega_X}$, we have $1-ax_1^2+x_2\in[-2.65,1.5]$ and $bx_1\in[-0.45,0.45]$, so $\varphi(\overline{\Omega_X})\subset\Omega_Y$, which proves (A2). To verify (A3), we insert $\varphi^{-1}$ twice into \eqref{eq:delay_map}, which yields \eqref{eq:henon_Phi}. The first two components of $\Phi$ form the linear map $x\mapsto(x_1,x_2/b)$. Since $b<1$, we obtain
\[
\|\Phi(x)-\Phi(x')\|\ \ge\ \big\|\big(x_1-x_1',\,(x_2-x_2')/b\big)\big\|\ \ge\ \|x-x'\|,\qquad x,x'\in\R^2 .
\]
Hence, $\Phi$ is injective on $\R^2$, $D\Phi(x)$ has rank two for every $x\in\R^2$, and $c_\Phi\ge1$. This proves (A3) with $V = \R^2$ and the bound on $c_\Phi$. For the bound on $L_\Phi$, note that the Frobenius norm of $D\Phi(x)$ is $\big(1+2b^{-2}+4a^2b^{-6}x_2^2\big)^{1/2}$, which is at most $52.08$ for $|x_2|\le0.5$. Since $\Omega_X$ is convex, the mean value inequality gives $L_\Phi\le\sup_{x\in\Omega_X}\|D\Phi(x)\|\le52.1$.

\smallskip\noindent(ii): The vertices $P_1,\ldots,P_4$ of $Q$ lie in $\overline{\Omega_X}$, so that $Q\subset\overline{\Omega_X}$ by convexity, and $\operatorname{int}Q\subset\Omega_X$, since $\Omega_X$ is an open box. That the image of $Q$ lies inside $Q$ is stated in \cite[Section~5]{Hen76}, and we include a proof for completeness. Each edge of the convex set $Q$ is a segment $P(t) = (1-t)P_i+tP_{i+1}$, $t\in[0,1]$, with $P_5 := P_1$. Since $\varphi$ is quadratic, the signed distance of $\varphi(P(t))$ to each of the four lines through the edges of $Q$ is, up to a positive factor, a quadratic polynomial in $t$ with rational coefficients, and we computed its minimum over $[0,1]$ in exact rational arithmetic. All sixteen minima are positive, i.e., $\varphi(\partial Q)\subset\operatorname{int}Q$. Since $\varphi$ is a homeomorphism of $\R^2$, the boundary of the compact set $\varphi(Q)$ is $\varphi(\partial Q)$. If there were $p\in\varphi(Q)\setminus Q$, a path in the connected open set $\R^2\setminus Q$ from $p$ to a point outside $\varphi(Q)$ would meet $\varphi(\partial Q)\subset\operatorname{int}Q$, a contradiction. Hence $\varphi(Q)\subset Q$, and since $\varphi(\operatorname{int}Q)$ is open, $\varphi(Q)\subset\operatorname{int}Q$. In particular, $\varphi(\operatorname{int}Q)\subset\operatorname{int}Q$.
\end{proof}

For the Duffing oscillator of \cref{subsec:ex_system}, we write $\Phi_2(x) = (\varphi^{-1}(x))_1$ for the second delay coordinate.

\begin{proposition}[Verification of \cref{ass:delay} for the Duffing oscillator]\label{prop:ex_assumption}
\leavevmode
\begin{enumerate}[(i)]
\item The flow of \eqref{eq:duffing} is complete, and $\varphi_t$ is a $C^\infty$-diffeomorphism of $\R^2$ with $\det D\varphi_t\equiv1$ for every $t\in\R$.
\item If $\varphi(\overline{\Omega_X})\subset\Omega_Y$ and $\partial_2\Phi_2<0$ on $\overline{\Omega_Y}$, then \cref{ass:delay} holds with $\Omega = \R^2$, $d = 2$, any $\delays\ge3$ and any $m\in\N$.
\item There is $\dt_0>0$ such that $\partial_2\Phi_2<0$ on $\overline{\Omega_Y}$ for all $0<\dt\le\dt_0$.
\end{enumerate}
\end{proposition}

For $\dt = 0.25$ and the domains of \cref{subsec:ex_system}, we find on a grid of width $0.02$ that $\varphi(\overline{\Omega_X}) \subset(-1.77,1.77) \times (-4.84,4.84) \subset \Omega_Y$ and $\max_{\overline{\Omega_Y}}\partial_2\Phi_2 = -0.0985$, so that the hypotheses of (ii) hold.

\begin{proof}
(i): The vector field $f$ is polynomial, and $H$ is conserved and coercive, so solutions are bounded and exist globally. Hence the flow maps are $C^\infty$-diffeomorphisms of $\R^2$, and $\operatorname{div}f = 0$ gives $\det D\varphi_t\equiv1$ by Liouville's theorem.

\smallskip\noindent(ii): By (i) and since $\eta$ is linear, (A1) holds with any $m\in\N$. Moreover, (A2) follows from $\varphi(\overline{\Omega_X})\subset\Omega_Y$, since $\overline{\Omega_X}\subset\Omega_Y$ by construction.

To verify (A3), note that the first two rows of $D\Phi(x)$ are $e_1^\top$ and $\nabla\Phi_2(x)^\top$, so $D\Phi(x)$ has rank two wherever $\partial_2\Phi_2(x)\neq0$. By compactness, the strict inequality $\partial_2\Phi_2<0$ on $\overline{\Omega_Y}$ persists on the convex set $V := \Omega_Y+B_\varepsilon$ for some $\varepsilon>0$, so that $\Phi$ is an immersion on $V$. If $x,\tilde x\in V$ with $\Phi(x) = \Phi(\tilde x)$, then $x_1 = \tilde x_1$, and the mean value theorem on the segment joining $x$ and $\tilde x$ yields $\xi\in V$ with $0 = \Phi_2(x)-\Phi_2(\tilde x) = \partial_2\Phi_2(\xi)\,(x_2-\tilde x_2)$, i.e., $x = \tilde x$. Hence, $\Phi$ is injective on $V$, which proves (A3).

\smallskip\noindent(iii): Since the flow and its derivatives depend smoothly on the initial value and on time, $D\varphi_{-\dt}(x) = I-\dt\,Df(x)+O(\dt^2)$ uniformly on the compact set $\overline{\Omega_Y}$. As $\partial f_1/\partial x_2\equiv1$, the entry $\partial_2\Phi_2(x)$ in the first row and second column equals $-\dt+O(\dt^2)$, uniformly in $x$. Hence $\partial_2\Phi_2\le-\frac{\dt}{2}<0$ on $\overline{\Omega_Y}$ for sufficiently small $\dt$.
\end{proof}

For the Lorenz system of \cref{subsec:lorenz}, $F(x) := x_1^2+x_2^2+(x_3-\sigma-r)^2$ satisfies $\frac{d}{dt}F(x) = -2\sigma x_1^2-2x_2^2-2\beta x_3^2+2\beta(\sigma+r)x_3$ and hence $|\frac{d}{dt}F(x)|\le C(1+F(x))$ along solutions, so that the flow of \eqref{eq:lorenz} is complete, and the time-$\dt$ flow map $\varphi := \varphi_{\dt}$ is a $C^\infty$-diffeomorphism of $\Omega = \R^3$, i.e., (A1) holds with any $m\in\N$. We check (A2) and (A3) numerically. On a grid of width $0.2$, we find $\varphi(\overline{\Omega_X})\subset[3.51,13.04]\times[1.62,14.69]\times[18.25,33.07]\subset\Omega_Y$. On a grid of width $0.5$ of $\overline{\Omega_Y}$, the singular values of $D\Phi$ range from $0.072$ to $208$, and for $4\cdot10^5$ random pairs $x\neq x'$ in $\Omega_Y$, the ratio $\|\Phi(x)-\Phi(x')\|/\|x-x'\|$ ranges from $0.19$ to $93$.

\end{document}